\documentclass[11pt,a4paper]{article}
\usepackage[T1]{fontenc}
\usepackage{lmodern,amsmath,amssymb,amsthm,microtype}
\usepackage[margin=24mm,top=23.5mm,bottom=20mm,headheight=14pt]{geometry}
\usepackage{booktabs}
\usepackage[hidelinks,hyperfootnotes=false,pdfauthor={Xiaoyu Liu},pdftitle={Partitioning graphs of large maximum degree into odd induced forests},
  pdfsubject={Graph colouring and induced forests},
  pdfkeywords={odd induced forest, vertex partition, maximum degree, list colouring}]{hyperref}
\newtheorem{theorem}{Theorem}[section]
\newtheorem{conjecture}[theorem]{Conjecture}
\newtheorem{lemma}[theorem]{Lemma}
\newtheorem{corollary}[theorem]{Corollary}
\newcommand{\F}{\mathbb F_2}
\newcommand{\odd}{\operatorname{od}}
\allowdisplaybreaks[1]
\title{\bfseries Partitioning graphs of large maximum degree\\[3pt] into odd induced forests}
\author{Xiaoyu Liu\thanks{Corresponding author. School of Mathematics and Statistics, Fuzhou University, Fuzhou 350108, China.\newline Email: \texttt{2143084225@qq.com}.}}
\date{}
\begin{document}
\maketitle
\vspace{-2.2em}
\begin{abstract}
An odd forest is a forest in which every vertex has odd degree.
We prove that, for every sufficiently large integer $D$, every graph
of maximum degree at most $D$ whose components have even order
admits a partition into at most $D+1$ sets inducing odd forests.
This confirms a conjecture of Aashtab, Akbari, Ghanbari and Shidani
for sufficiently large maximum degree. The bound is sharp for
infinitely many values of $D$. Our proof combines spanning trees
with controlled incidences, probabilistic partial colouring and
list colouring. We also obtain the same bound for arbitrary feasible
prescriptions of degree parity.
\end{abstract}


\section{Introduction}
A graph is \emph{odd} if all its vertices have odd degree.
For a finite simple graph $G$, let $\odd(G)$ denote the minimum
number of parts in a partition of $V(G)$ into sets inducing odd
graphs. Write $\odd_F(G)$ for the corresponding minimum when
each part must induce a forest as well. We call the latter
partition an \emph{odd forest colouring}. Thus every vertex has
an odd number of neighbours of its own colour, and there is no
monochromatic cycle.

Both parameters are finite precisely when every component of $G$
has even order. Necessity follows by applying the handshaking lemma
within each component and each colour. For sufficiency, Scott's
perfect forest theorem~\cite{Scott} gives a spanning forest whose
components are induced odd trees (see also Gutin~\cite{Gutin}).
Giving these trees distinct colours suffices. We seek bounds on the
number of colours in terms of the maximum degree.

For partitions into odd induced subgraphs, Zeng~\cite{Zeng} showed
that $\odd(G)\le 2$ whenever $G$ has a bipartition in which each
vertex has an odd number of neighbours in the opposite part.
Belmonte, Harutyunyan, K\"ohler and
Melissinos~\cite{BHKM} proved $\odd(G)\le 2\Delta(G)-1$ for
nonempty graphs with even components. Neither result requires
the colour classes to induce forests.

For the forest parameter, Aashtab, Akbari, Ghanbari and
Shidani~\cite{AAGSh} proved that a connected
graph of even order satisfies $\odd_F(G)\le4$ if it is planar or
subcubic. They proposed the following conjecture.

\begin{conjecture}[Aashtab et al.~{\cite{AAGSh}}]\label{conj:odd}
For every connected graph $G$ of even order,
\[
 \odd_F(G)\le \Delta(G)+1.
\]
\end{conjecture}

We prove Conjecture~\ref{conj:odd} for graphs of sufficiently large
maximum degree.

\begin{theorem}\label{critical}
There is an absolute integer $D_0$ such that, for every integer
$D\ge D_0$, if $\Delta(G)\le D$ and all components of $G$ have
even order, then
\[
 \odd_F(G)\le D+1.
\]
\end{theorem}

The threshold is independent of the order of $G$. In particular one
may take $D=\Delta(G)$ whenever $\Delta(G)\ge D_0$.
Corollary~\ref{prescribed} gives a version in which each vertex has
its own prescribed degree parity.

\medskip
For $D\equiv2,3\pmod4$, subdivide each edge of $K_{D+1}$ once,
as in~\cite{AAGSh,Scott}. The resulting graph has even order
$(D+1)(D+2)/2$. Each new vertex must have the colour of exactly
one of its two neighbours. Hence the original vertices must have
pairwise distinct colours, even without the forest condition.
This proves sharpness for all sufficiently large $D$ in these two
residue classes (see also~\cite{AAGSh}).

\medskip
If we delete two adjacent vertices and try to give them a common
colour later, their neighbours may forbid almost $2D$ colours. We instead colour a region whose boundary
is small at every vertex after a suitable contraction. Two issues
govern the construction. A vertex with few neighbours must find a
partner, and a choice that fixes its own parity can change the parity
at that partner.

In Section~\ref{sec:critical} we establish structural properties of
critical graphs and develop the spanning tree tools used in
Sections~\ref{sec:reserve} and~\ref{sec:two}.

In Section~\ref{sec:region} we assign each vertex of degree at most
$\lceil(\log D)^2\rceil$ to a neighbour, called its \emph{owner}.
Whenever the owner's colour occurs just once in the neighbourhood,
the vertex can be attached as a leaf of that colour. Theorem~\ref{two},
proved in Section~\ref{sec:two}, supplies two choices with
small load for every such vertex. We choose owners, contract the
resulting stars and find the region in this multigraph.

In Section~\ref{sec:reserve} we set aside a collection of stars.
The reserve must tolerate both the loss of certain leaves and the
addition of vertices left over from the main colouring. A tree
chosen using Lemma~\ref{connector} lets us partition what remains
into connected sets of even order and bounded degree sum. The
number of edges between these sets that matter for colouring can
then be controlled in a suitable order.

In Section~\ref{sec:colour} we prepare monochromatic stars using
random marks. In Section~\ref{sec:main} we use these stars to prove
Theorem~\ref{critical}. Vertices with sparse neighbourhoods choose
among them by a theorem of Vu. In dense neighbourhoods we first
arrange for many colours to occur twice. This leaves many available
colours after a maximal extension by pairs. At adjacent uncoloured
vertices the available sets must be disjoint, except on a sparse
graph of additional constraints. Lemma~\ref{lem:residual} turns
this disjointness into a bound on clique size and uses a theorem of
Molloy to finish with few additional colours.

Section~\ref{sec:two} proves the counting estimate in Theorem~\ref{two}.
In Section~\ref{sec:parities} we extend Theorem~\ref{critical} to
prescribed degree parities and discuss the remaining cases of
Conjecture~\ref{conj:odd}.

\medskip
Set $K=D+1$. A graph $G$ of maximum degree at most $D$ with
even components is \emph{critical} if it admits no odd forest
colouring from $[K]=\{1,\ldots,K\}$ but every proper induced
subgraph with even components does. If Theorem~\ref{critical}
fails, taking minimal induced counterexamples gives critical
graphs for arbitrarily large $D$. We work with this sequence, so
$o(1)$ always refers to $D\to\infty$, uniformly in the order of the graph.
We write $|G|=|V(G)|$, $d(v)=d_G(v)$, $N(v)=N_G(v)$,
$N[v]=N(v)\cup\{v\}$ and $d_Y(v)=|N(v)\cap Y|$.
The exterior of a vertex set is the graph induced by its complement.
When $J$ is a graph or multigraph, $d_{Y,J}(v)$ counts its edges
from $v$ into $Y$, and $N_J(Y)$ is the external neighbourhood of $Y$.
We identify a subgraph with its vertex set in set operations and
write $N(Y)=N_G(Y)$.
We write $F\setminus J$ for deletion of the edges of $J$ from $F$.
Multigraph degrees and cuts count multiplicities. Component parity
refers to order. Logarithms are natural.

We use one elementary parity observation repeatedly. For an even
set of vertices of a tree, pair them arbitrarily and take the
symmetric difference of the joining paths. Exactly the specified
vertices then have odd degree. In particular, reversing those
edges in an orientation toggles precisely their indegree parities.

\section{Critical graphs and the choice of spanning trees}\label{sec:critical}

Fix a critical graph $G$.
The following reduction extends one of Belmonte et al.~\cite{BHKM}.
From Theorem~\ref{two} onwards we take $D$ sufficiently large.

\begin{lemma}\label{pair}
The graph $G$ is $3$-connected. If $D\ge4$, any two vertices
of degree three have at most one common neighbour. Moreover,
\begin{equation}\label{union}
 |N[u]\cup N[v]|\ge K+2\quad(uv\in E(G)),\qquad
 \delta(G)\ge K-D+2.
\end{equation}
\end{lemma}
\begin{proof}
Minimality gives connectivity and $|G|\ge4$. If $z$ is a
cutvertex, colour each odd component of $G-z$ together with $z$,
and each even component alone, giving $z$ a colour absent on its
neighbours there. Align the colours at $z$ by permutations.
Its monochromatic degree is odd since there are an odd number
of odd components, and gluing forests at $z$ creates no cycle.
Here each even component admits the required missing colour because
$K>d(z)$.

Suppose $G-\{u,v\}$ is disconnected. Each component meets both
neighbourhoods. If all components are even, one sends at most
$D$ edges to $\{u,v\}$. Colour it and its connected complement
separately. A uniform permutation on one side gives at most
$D/K<1$ expected monochromatic crossing edges.

Otherwise partition the components into unions $A,B$ of odd
order, possible since the number of odd components is positive and
even. Both $G[A\cup\{u\}]$ and $G[B\cup\{v\}]$ are connected and
even, so colour them separately. In permuting the second
palette, choose the image of the colour of $v$ to avoid colours
on $\{u\}\cup(N(v)\cap A)$, and the preimage of the colour of $u$
to avoid those on $\{v\}\cup(N(u)\cap B)$. Even for a nonedge
$uv$ each set excludes at most $D$ colours since $v$ meets $B$
and $u$ meets $A$. The domains and images are distinct, so these
choices extend to a permutation preventing all crossing agreements.
Both cases contradict criticality.

For an edge $uv$, colour the connected even graph $G-\{u,v\}$. If fewer than
$K$ vertices lie in $(N[u]\cup N[v])\setminus\{u,v\}$, give $u,v$
a common colour missing there. This proves the first inequality
in~\eqref{union}. The second follows from
$|N[u]\cup N[v]|\le d(u)+d(v)$.

Finally, let $a,c$ have degree three and share neighbours $b,d$,
where $D\ge4$. By~\eqref{union} every neighbour of a cubic vertex
has degree $D$ and the three neighbours of that cubic vertex are independent.
In the connected graph $G-\{b,d\}$, the vertices $a,c$ are leaves.
Deleting both leaves gives a connected even graph, which we colour by
criticality. Each pair $a,b$ and $c,d$ sends at most $D-1$ edges to
this graph, so the pairs can take distinct missing colours. They
create only isolated monochromatic edges, a contradiction.
\end{proof}

The proof of~\eqref{union} only used $K>D$. In particular the
same reduction with $K=2D-1$ gives $\odd_F(G)\le 2D-1$ for $D\ge2$,
since then $K+2>2D$. The rest of the proof addresses the loss
between that bound and $D+1$.

\bigskip
Put $t=\lceil(\log D)^2\rceil$. The next theorem gives each vertex
of degree between $3$ and $t$ a choice of two distinct neighbours
while bounding the number of times any vertex is chosen.
We prove the estimate in Section~\ref{sec:two}.

\begin{theorem}\label{two}
For every sufficiently large $D$ and every critical graph $G$, let $V_h=\{v:d(v)\ge D/2\}$ be the high vertices. For every $A\subseteq V_h$ with
$|A|\ge2$ we have
\[
 \bigl|\{y:3\le d(y)\le t,\ |N(y)\setminus A|\le1\}\bigr|
 <2D^{9/10}(|A|-1).
\]
Consequently every vertex $y$ with $3\le d(y)\le t$ can be given
two distinct neighbours so that any vertex occurs in at most
$4\lceil D^{9/10}\rceil$ pairs.
\end{theorem}

For the consequence, form a network with a source, the small vertices
$y$, the high vertices and a sink. Give each arc from the source to
a small vertex capacity two and each arc from a small vertex to a
neighbour capacity one. All neighbours are
high by Lemma~\ref{pair}. Give each high vertex capacity
$4\lceil D^{9/10}\rceil$ to the sink. For the set $A$ of high
vertices on the source side the cut condition is
\[
 \sum_y (2-|N(y)\setminus A|)_+\le4\lceil D^{9/10}\rceil|A|.
\]
For $|A|\le1$ the sum vanishes. Otherwise each positive term is
at most two and is counted by the estimate. Integral max-flow
therefore supplies the pairs.

\bigskip
\phantomsection\label{sec:connect}
We round spanning trees subject to two families of constraints,
one counting endpoints and the other controlling conflicts.
We adapt the spectral method of Guo, Fang and Lu~\cite{GFL}
to faces of tree polytopes. Nonnegative one-sided constraints
require just one exponential weight per row. We give the argument
in full. The spanning tree polytope is the convex hull of the
incidence vectors of spanning trees. In a product of such polytopes
a vertex represents one tree in each factor.

\begin{lemma}\label{round}
Let $\mathcal P$ be a product of spanning tree polytopes on
disjoint coordinate sets with $n$ coordinates in total, and let
$x^0\in\mathcal P$. Let $\mathcal R,\mathcal B$ be two families
of subsets of the coordinates. Every member of $\mathcal R$ has
size at most $D^7$, and each coordinate lies in at most $D^6$ members
of $\mathcal R$ and at most $100$ members of $\mathcal B$.
For sufficiently large $D$ there is an integral $x\in\mathcal P$
such that, writing $x(R)=\sum_{j\in R}x_j$, we have
\[
 x(R)\le 2x^0(R)+O(\log D)\quad(R\in\mathcal R),\qquad
 x(B)\le x^0(B)+10000\quad(B\in\mathcal B).
\]
\end{lemma}
\begin{proof}
Assume $n>0$. At the current point $x$, initially $x^0$, take
its minimal face and write $V$ for its $s'$ fractional coordinates.
The face has dimension at least $s'/2$. Indeed, for each $e\in V$
take two tuples of trees on the face differing at $e$. Adding
$e$ to the tree missing it creates a cycle with another edge
$f$ crossing the cut made by deleting $e$ from the other tree.
Swapping $e,f$ in both trees preserves the sum of the tuples,
so both new tuples belong to the face. Thus $f\in V$ (integral
coordinates are fixed) and the difference of the two unit vectors
is parallel to the face. The graph of such pairs on $V$ has no
isolates, so these differences span a space of dimension $s'$
minus the number of components, at least $s'/2$.

Retain $x(B)=x^0(B)$ while $|B\cap V|>10000$, at most $s'/100$
equations by column frequency. On passing to subfaces $V$ can
only shrink, so a dropped sum can increase by at most $10000$.
Similarly monitor $R\in\mathcal R$ while $|R\cap V|>128$, allowing
a final increase of $128$. Once $s'\le128$, take any vertex of
the face. Otherwise set $\theta=1/256$, $\eta=1/(16n)$ and
\[
 w_R=D^{-20}\exp\left(\theta(x(R)-2x^0(R))+
           100\theta^2\sum_{j\in R}x_j(1-x_j)\right),\quad
 M=\eta\mathbf1\mathbf1^{\mathsf T}+\sum_R w_R p_Rp_R^{\mathsf T},
\]
where $R$ ranges over monitored rows and $p_R$ indicates $R\cap V$
in $\mathbb R^V$. With $L$ the largest eigenvalue of $M$, keep
$L-\eta\|x\|_2^2$ nonincreasing, using all coordinates in the norm.
Initially $w_R\le D^{-20}$ since $x_j(1-x_j)\le x_j$, so the
maximum row sum is at most $1/16+D^{-7}$. As the norm term is
at most $1/16$, this gives $w_R\le L<1$ throughout. Hence
$x(R)\le2x^0(R)+5120\log D$ until monitoring stops, giving total
additive error $5120\log D+128$.

\medskip
Minimise the potential on the current face subject to the retained
equations, keeping $V$ and the monitored rows fixed. We show the
minimiser lies in a proper subface. The row bounds hold there
before any constraints are dropped. Passing to its minimal face
takes a principal submatrix of $M$ and drops positive semidefinite
terms, so cannot increase the potential. Finite descent then
proves the lemma.

Suppose instead the minimiser lies in the relative interior.
There $M$ is entrywise positive, so its top eigenvalue is simple
with unit positive eigenvector $v$. The eigenspaces with eigenvalues
at least $L/2$ span a space $E$ of dimension at most $2+2s'/128$,
since
\[
 \operatorname{tr} M
 \le L+\frac1{128}\sum_R w_R |R\cap V|^2
 \le L+\frac{s'L}{128},
\]
by taking the quadratic form at $\mathbf1$.
In the tangent space of the face impose the retained equations
in homogeneous form and the linear conditions
$\operatorname{proj}_E M'[z]v=0$ on the direction $z$.
The remaining space has dimension at least
$s'/2-s'/100-2-2s'/128>s'/4$ since $s'>128$.

For these directions, the second derivative formula for a simple
eigenvalue gives
\begin{equation}\label{eigen}
 L''[z,z]\le v^{\mathsf T} M''[z,z]v+
                         \frac4L\|M'[z]v\|_2^2 .
\end{equation}
Indeed differentiating the eigenvector equation in an orthonormal
eigenbasis gives the additional terms
$2|v_i^{\mathsf T}M'[z]v|^2/(L-\lambda_i)$ for the other eigenvectors.
The surviving denominators exceed $L/2$.

Write $g_R=\nabla_V\log w_R$ and define
\[
 U=\sum_R w_R(p_R^{\mathsf T}v)^2g_Rg_R^{\mathsf T},\qquad
 J=200\theta^2\sum_R w_R(p_R^{\mathsf T}v)^2\operatorname{diag}(p_R).
\]
Direct differentiation gives $v^{\mathsf T}M''[z,z]v=z^{\mathsf T}(U-J)z$.
Moreover $\|M'[z]v\|_2^2\le Lz^{\mathsf T}Uz$, since the matrix with
columns $\sqrt{w_R}p_R$ has squared operator norm at most $L$ and
the coefficients in this expansion are
$\sqrt{w_R}(p_R^{\mathsf T}v)(g_R^{\mathsf T}z)$.
As $|(g_R)_j|\le2\theta(p_R)_j$, we have $5U_{jj}\le J_{jj}/10$.

There is a nonzero allowed direction with
$z^{\mathsf T}(5U-J)z\le0$. Indeed both matrices vanish on the
coordinates where $J_{jj}=0$. On the other coordinates the positive
semidefinite matrix $J^{-1/2}(5U)J^{-1/2}$ has trace at most $s'/10$,
so $5U-J$ has at most $s'/10$ positive eigenvalues by congruence.
The nonpositive spectral subspace therefore intersects the allowed
space of dimension greater than $s'/4$ nontrivially. For a nonzero
direction in this intersection,~\eqref{eigen} gives $L''[z,z]\le0$.
The term $-\eta\|x\|_2^2$ now gives strictly negative second derivative
of the potential. Both signs of a sufficiently small step remain
feasible, contradicting minimality.
\end{proof}

\begin{lemma}\label{connector}
Let $Q$ be a nonempty loopless multigraph with nonnegative edge
capacities $c_e$. Suppose that the edges crossing every partition
of the vertices into $j$ nonempty parts have total capacity at least
$j-1$. Write $c(A)=\sum_{e\in A}c_e$.
Let $\mathcal B$ be a family of subsets of $E(Q)$ such that
$c(B)\le 10^{-6}$ for every $B\in\mathcal B$ and each edge
belongs to at most four members of $\mathcal B$.
Let $\mathcal R$ be a family of sets of at most $D^5$ edges each,
with each edge in at most $D^5$ sets. For sufficiently large $D$
there is a spanning tree $T$ containing at most one edge from each member of $\mathcal B$ and
satisfying, for $q=10^6$,
\[
 |T\cap A|\le 2q c(A)+O(\log D)\qquad(A\in\mathcal R).
\]
\end{lemma}
\begin{proof}
The one-vertex case is immediate. Suppose $|Q|\ge2$. The capacities dominate a point $y$ of the
spanning tree polytope. For nonnegative edge weights let $j(a)$
count components formed by edges of weight at most $a$. Heavier
edges have total capacity at least $j(a)-1$. Integrating shows
the weighted capacity is at least $\int_0^\infty(j(a)-1)\,da$,
the minimum tree weight by Kruskal's algorithm. This proves the
claim by separation from the sum of the polytope and the nonnegative
orthant, since any functional bounded below there is nonnegative.

Apply Lemma~\ref{round} to $q$ copies of $y$, including all copies
in each row and group. Row sizes are at most $qD^5\le D^7$.
The union of the resulting trees, keeping copies distinct, satisfies
the row bounds and contains at most $10001$ copies per group.
Joining copies in a common group gives a conflict graph of maximum
degree $h\le40000$.

\medskip
We give an elementary exchange argument in the spirit of independent
transversals~\cite{GH} (see also the matroidal Hall theorem~\cite{AB}).
Take a forest $I$ on the full vertex set with as many edges of
the union as possible subject to having no conflicting pair.
Suppose it is disconnected, counting isolated vertices.
Consider sequences of distinct edges $a_1,\ldots,a_k$ outside $I$,
pairwise nonconflicting. Let $B_i$ be the set of edges of $I$
conflicting with $a_i$. Require that the $B_i$ be nonempty and
pairwise disjoint, and that $a_i$ join two components of
$I\setminus\bigcup_{j<i}B_j$. Allow the empty sequence. Over all
such maximum forests and sequences minimise
\[
 (|B_1|,\ldots,|B_k|,\infty)
\]
lexicographically.

Put $B=\bigcup_i B_i$. Each of the $q$ trees has at least $|B|+1$
edges crossing the components of $I\setminus B$. At most
$(h+1)(k+|B|)$ copies are equal to or conflict with an edge of
$B\cup\{a_1,\ldots,a_k\}$. Since $q>2(h+1)$ and $k\le|B|$,
there is a crossing edge $e$ avoiding them all. It is outside $I$.
If it conflicts with any edge of $I$, we can append it and improve
the sequence. So it has no conflict with $I$.

By maximality $I+e$ has a cycle meeting $B$, possibly a cycle of
two parallel copies. Let $i$ be the least index it meets, choose
$b$ on the cycle in $B_i$, and replace $I$ by $I-b+e$. For each
$j\le i$ the components after deleting $\bigcup_{\ell<j}B_\ell$
are unchanged, since the exchange cycle avoids these blockers.
Thus through $a_i$ the only change is the loss of $b$ from $B_i$.

If $B_i$ remains nonempty, this prefix improves the tuple. Otherwise
use $a_i$ as the next candidate and retain the prefix through
$i-1$. The candidate lies outside the new forest, conflicts with
neither the forest nor the prefix, and crosses components after the
prefix blockers are deleted. These are exactly the properties of
$e$ used in the preceding exchange. If adding $a_i$ does not enlarge the forest, its fundamental cycle must meet
some $B_j$ with $j<i$, since deleting the remaining prefix blockers
separates the ends of $a_i$. This descent
ends in an enlargement or a lexicographic improvement, a contradiction.
\end{proof}

\section{Assigning small vertices and choosing a region}\label{sec:region}
A vertex of degree at least $D/2$ in $G$ is \emph{high}, and the
others are \emph{low}. Low vertices form an independent set by
Lemma~\ref{pair}. For $v\in V(G)$ write
\[
 P_G(v)=e_G(N_G[v],V(G)\setminus N_G[v])
       =\sum_{c\in N_G(v)} |N_G(c)\setminus N_G[v]| .
\]
This counts induced paths on three vertices with $v$ as one end.

\medskip
We choose the constants now so the dependencies in
Sections~\ref{sec:colour} and~\ref{sec:main} are explicit.
By Vu's theorem~\cite{Vu}, there is an absolute $C\ge1$ such that
a graph of maximum degree at most $m$ with at most $m^2/f$ edges
in each neighbourhood has list chromatic number at most $Cm/\log f$
for each fixed $f>1$ and all sufficiently large $m$.
One may add a disjoint star to attain the upper bound $m$. Set
\[
 \delta=10^{-5},\quad \beta=\delta^2/2,\quad a=10^{-6},\quad
 c=e^{-40}\beta/200 .
\]
Fix $0<\nu<10^{-8}$ so small that $64C/\log(1/\nu)<ac/2$.
Put
\[
 \sigma=e^{-40}a\nu/200,\quad \gamma=\sigma/100,\quad
 \rho=10^{-14}\gamma,\quad M=10^{16}/\rho,\quad s=\lceil20M\rceil .
\]
A high vertex $v$ is \emph{regular} if $P_G(v)\ge2\beta D^2$
and \emph{exceptional} otherwise.
Regular vertices supply paths for Lemma~\ref{rounds}. At exceptional
vertices few edges leave the closed neighbourhood, allowing us to
colour nearby pairs directly.
Choose fixed constants
$\varepsilon=10^{-12}\rho$,
$\zeta=\varepsilon/1000$ and $\eta=\zeta/100$.
Put
\[
 t=\lceil(\log D)^2\rceil,\qquad
 T=\{v:d(v)\le t\},\qquad X=\{x:d_T(x)\ge\eta D\}.
\]
Call the vertices in $T$ \emph{small} and the others \emph{ordinary}.
Thus an ordinary vertex can be low or high. All
neighbours of $T$ are high and in particular every member of $X$
is high. The constant $\nu$ is fixed before $\sigma$ and the
remaining constants are chosen, and all these choices precede the
choice of $D$.

\medskip
We use the symmetric
Lov\'asz local lemma in the form $ep(h+1)\le1$, where events
have probability at most $p$ and share trials with at most $h$
others. Our dependence bounds are polynomial in $D$, so failure
probabilities $\exp(-\Omega(t))$ suffice. We apply Chernoff bounds
to independent summands in $[0,m]$ by dividing by $m$. In particular,
if a sum of independent random variables in $[0,m]$ has mean
$\mu=O(w)$, then a deviation of at least a fixed positive
multiple of $w$ has probability at most $2\exp(-\Omega(w/m))$.
In Section~\ref{sec:two} we also use the lopsided local lemma. It suffices
to bound the probability of each event conditional on avoidance of
any set of its nonneighbours whenever the conditioning has positive probability.
For these probabilistic tools see, for example,~\cite{AS}.

\bigskip
For an ordinary vertex $v$ and a set $U$ write $P(v,U)$ for the
number of induced paths $v,c,z$ of length two in $G$ with $z\notin U$.
By definition and~\eqref{union}, respectively,
\[
 P_G(v)\ge 2\beta D^2 \quad\text{for regular high }v,\qquad
 P_G(v)\ge Dd(v)/2 \quad\text{for low }v.
\]
For the second inequality each neighbour of $v$ has at least
$K+1-d(v)$ neighbours outside $N_G[v]$.

\begin{lemma}\label{preassign}
There is a map $p:T\to V(G)\setminus T$ with $p(y)\in N_G(y)$,
such that $|p^{-1}(u)|\le D^{0.93}$ for all $u$. The set $R$ of
vertices receiving an odd number of assignments consists entirely
of high vertices outside $X$. For every ordinary vertex $v$,
$d_R(v)\le 0.6d(v)$. For every regular high or ordinary low
vertex $v$ we have $P(v,R)\ge 0.4P_G(v)$.
\end{lemma}
\begin{proof}
By Theorem~\ref{two}, give each $y\in T$ two distinct neighbours
$A_y$ so that every vertex occurs in at most $q=5D^{9/10}$
of these pairs. All neighbours of small vertices are high
by~\eqref{union}.

\medskip
Each vertex of $X$ will need its own pool of choices.
Given nonempty $S\subseteq X$, at most $q|S|$ pairs meet $S$,
and each corresponding $y$ sees at most $t$ members of $S$.
Some $x\in S$ therefore sees at most $tq=o(D)$ such vertices.
Starting with $S=X$, repeatedly remove such an $x$, recording as
candidates its small neighbours $y$ with $A_y\cap S=\varnothing$
just before removal. There are at least $\eta D/2$ candidates.
Each is a candidate at most $t$ times, so Hall's theorem gives
disjoint pools $U_x$ of $\lfloor\eta D/(2t)\rfloor$ candidates
per vertex. For each pooled $y$ fix $u(y)\in A_y$. If $y\in U_x$
and $u(y)\in X$, then $u(y)$ precedes $x$ in the removal order.

\medskip
For each ordinary $v$ take a row of weights $a_z$ indicating
$N_G(v)$. For regular high and ordinary low $v$ take another row
counting induced paths $v,c,z$ per end $z$, divided by $d(v)$.
The weights lie in $[0,1]$ with row sum $W\ge t$ by the path
bounds above. Each row has support at most $D^2$ and each vertex
occurs in at most $2D^2$ supports.

Choose $z_x$ uniformly and independently in $U_x$. In every row
we can ensure $\sum_x a_{u(z_x)}\le W/20$. Indeed disjointness
and the pair bound give expectation at most
$qW/\lfloor\eta D/(2t)\rfloor=o(W)$. Each row uses at most $qD^2$
trials and each trial affects at most $2D^3$ rows. Chernoff's
bound gives failure probability $\exp(-\Omega(W))$, so the local
lemma applies.

Fix such a choice and take the multigraph of the pairs $A_y$ except those of the
chosen $z_x$. In each component with an odd number of edges pick
a representative uniformly from two fixed distinct vertices,
independently across components. Their total weight in any row
has expectation at most $W/2$. With the first choices fixed, a second local lemma application
bounds it by $0.55W$ simultaneously, with at most $D^2$ trials per row and
$4D^2$ rows per trial.

Orient the edges so exactly these representatives have odd
indegree. In each component the sum of the indegrees is the number
of edges, so an arbitrary orientation has an even number of incorrect
parities. Reverse a suitable set of tree edges as in Section~1. Assign the corresponding $y$ to
the head. In reverse removal order assign $z_x$ to $x$ if its
count is odd, and to $u(z_x)$ otherwise. Later assignments leave
the resulting even count at $x$ unchanged. Thus $R$ lies outside
$X$ among the representatives and the vertices $u(z_x)$, of
combined weight at most $0.6W$ per row. The two row types give
the required inequalities, and each vertex receives at most
$q+1\le D^{0.93}$ assignments.
\end{proof}

\bigskip
Contract each star $C_u=\{u\}\cup p^{-1}(u)$ to its ordinary
centre $u$, dropping loops but keeping parallel edges, to obtain
$L$. An edge arising from a small end is \emph{virtual} and owned
by the centre to which that end was assigned. It joins high vertices.
Each vertex owns at most $tD^{0.93}=o(D)$ virtual edges, and
\[
 d_L(v)=d(v)+\sum_{y:p(y)=v}(d(y)-2)=d(v)+o(D).
\]
Low degrees are unchanged. A pair has at most one original edge
and at most $D^{0.93}$ virtual edges per owner.

\begin{lemma}\label{region}
Put $\xi=\min\{\zeta,\eta/100\}$. There is a connected induced
subgraph $H$ of $G$ of even order whose exterior is connected or empty.
Write $O=V(H)\setminus T$, $T_H=T\cap V(H)$ and $F=G[O]$.
After at most one change to $p$, update the sets $C_u$ and let $R$
denote the vertices in $O$ receiving an odd number of assignments.
The following hold.
\begin{enumerate}
\item $T_H=\{y\in T:p(y)\in O\}$, $|O|>D/5$ and
$|p^{-1}(u)|\le D^{0.94}$ for every $u$. Each $C_u$ with $u\in O$
sends at most $\xi d(u)$ edges to the exterior of $H$.
\item Contracting these stars in $H$ gives a multigraph $F^+$
with $(1-\xi)d(v)\le d_{F^+}(v)\le(1+\xi)d(v)$ for each $v\in O$.
Every cut of $F^+$ with at least $D/20$ vertices on each side has
at least $MD$ edges.
\item $R$ is disjoint from $X$ and $d_R(v)\le0.65d(v)$ for
ordinary $v$. In the original graph
\begin{equation}\label{eligiblebase}
 P(v,R)\ge
 \begin{cases}
   \beta D^2/2 & \text{for regular high }v,\\
   Dd(v)/8 & \text{for ordinary low }v.
 \end{cases}
\end{equation}
\end{enumerate}
\end{lemma}
\begin{proof}
Put $\tau=\xi/4$. For $A\subseteq V(L)$ let $b_A(v)$ count edges
of $L$ from $v$ to $V(L)\setminus A$. Choose a smallest set $A$
of at least $D/20$ vertices such that $L[A]$ is connected, $L-A$
is connected or empty, and
\[
 \Psi(A)=\sum_{v\in A}
  \frac{\min\{b_A(v),\tau d(v)\}^2}{d(v)}\le 10MD.
\]
The whole graph qualifies. Indeed, delete both ends of an
edge and colour the connected remainder by criticality. This
colouring must use all $K$ colours, since otherwise an unused
colour would suffice for the deleted pair. Giving that pair
a fresh colour yields $K+1$ nonempty classes. Each contains
an edge and hence a high vertex by~\eqref{union}. Thus $L$ has
at least $K+1$ vertices.

\medskip
Suppose $U\subseteq A$ has $|U|\le D/4$ and at most $2MD$ edges
to $A\setminus U$. Put $U_h=\{u\in U:d(u)\ge D/2\}$.
Of the degree sum in $L$ over $U_h$, internal original edges
account for at most $|U||U_h|$ and internal virtual edges for
$o(D)|U_h|$ even counting both ends, since their owners are in $U_h$.
Thus at least $(D/4-o(D))|U_h|$ edges leave $U$ from $U_h$.
Each high vertex with $b_A(v)\ge\tau d(v)$ contributes at least
$\tau^2D/2$ to $\Psi(A)$, so there are at most $20M/\tau^2$
such vertices. They contribute at most $D+o(D)$ boundary edges
each, and the other high vertices contribute at most $\tau D$ each.
Separating the boundary of $A$ from the cut within $A$ gives
\[
 (1/4-\tau-o(1))|U_h|\le 2M+20M/\tau^2+o(1),
\]
hence $|U_h|=O(1)$. The low vertices of $U$ send just $O(D)$
edges into $A$ by independence and the cut bound. Those with
$b_A(v)\ge\tau d(v)$ have degree sum at most $\Psi(A)/\tau^2$,
and the others retain at least a fraction $1-\tau$ inside $A$.
Thus $|U|=O(D/t)=o(D)$.

Taking $U=A$ rules out $|A|\le D/4$. If a cut in $L[A]$ with
both sides of size at least $D/20$ has at most $2MD$ edges, take
a smallest such cut. Both sides have size greater than $D/4$,
so both induce connected graphs. Indeed, moving a smallest component
of a disconnected side reduces the cut while leaving at least half
of that side, more than $D/20$ vertices. Keep the side $A'$
contributing less to $\Psi(A)$, breaking ties arbitrarily. The
discarded side meets the old exterior if nonempty, since then
its contribution is positive. Thus the new exterior is connected.
Each new boundary edge adds at most $2\tau$ by the slope of the
capped square, so $\Psi(A')\le5MD+4\tau MD<10MD$, a contradiction.

\medskip
Suppose $b_A(v)\ge\tau d(v)$ for $v\in A$. By the cut bound
$L[A]-v$ has a component $A'$ containing all but fewer than
$D/20$ remaining vertices. Otherwise group components into two
sides of size at least $D/20$ each (if all are small, accumulate
until reaching $D/20$ and use $|A|>D/4$). Placing $v$ on one
side gives a cut of size at most $d_L(v)\le2D$.
The exterior of $A'$ is connected through $v$.

Let $m_x$ count edges from $v$ to $x\in A'$ and put
$u_x=\min\{b_A(x),\tau d(x)\}$. The increase at retained vertices
is at most
\[
 \sum_{x\in A'}\frac{2u_xm_x+m_x^2}{d(x)}
 \le 2\sqrt{\Psi(A)S}+S,\qquad S=\sum_{x\in A'}\frac{m_x^2}{d(x)}.
\]
If $v$ is low, $S\le2d(v)/D$ since its neighbours are high and
these edges are simple. The increase is then $O(\sqrt{d(v)})=o(d(v))$.
If $v$ is high, the low neighbours contribute at most $2D/t$ to $S$,
and the others at most $2(1+2D^{0.93})d_L(v)/D=o(D)$.
Again the increase is $o(d(v))$. In both cases the saving at $v$
is $\tau^2d(v)$, contradicting minimality.

\medskip
Expand the stars in $A$. If their union is even, take it as $H$.
Otherwise its connected exterior is nonempty. Choose $C_v$
meeting it by an edge. Move
$C_v$ to the exterior if $|C_v|$ is odd. Otherwise $v\notin X$
and some $y$ is assigned to $v$. If $y$ has an exterior neighbour,
move just $y$, assigning it to that neighbour. If not, take
another neighbour $x\ne v$ of $y$ inside the region. Move
$C_v\cup C_x$ if $|C_x|$ is odd. Otherwise move $C_v\setminus\{y\}$
and assign $y$ to $x$, which is outside $X$.

Each move transfers a connected odd set meeting the old exterior.
In the last case the old boundary edge at $C_v$ survives because
$y$ had no exterior neighbour. Thus the new region has even order
and its exterior stays connected. When only $y$ moves out, the
retained centre $v$ loses one assignment. In the last case the
retained centre $x$ gains one. In either case the affected centre
previously had an even-sized star and hence an odd number of
assignments. Its count becomes even. No other retained centre changes
its count, so the new $R$ is a subset of the old one. Both the neighbour bound and the path bounds in
part~3 follow directly from Lemma~\ref{preassign}.

At most two centres moved, leaving $|O|>D/5$. The boundary increase
is at most two at low vertices and $2(1+2D^{0.93})+t$ at high
ones, by the multiplicity bound and one possible reassignment.
Thus $b_A(v)<\tau d(v)$ gives the required boundary, and subtracting
it from the contracted degrees gives the bounds on $d_{F^+}$.
A cut of $F^+$ with both sides of size at least $D/20$ extends
to one of $L[A]$ by adding the removed centres to one side,
increasing its size by at most $4D+t$. It therefore has at least
$2MD-4D-t\ge MD$ edges.

Finally every component of $F^+$ contains a high vertex by
positive minimum degree and low-vertex independence. A component
of size at most $D/4$ is impossible by the internal incidence
estimate above, since each high vertex has degree at least $(1-\xi)D/2$
and owns only $o(D)$ virtual edges. Hence the cut bound implies
connectivity of $F^+$ and thus of $H$.
\end{proof}

\section{A reserve with adjustable attachments}\label{sec:reserve}
We work inside $H$ with the notation of Lemma~\ref{region}.
Edges of $F^+$
inherited from $F$ are called real. The other edges, called virtual,
retain the small vertex $y\in T_H$ as their label and join its owner
$p(y)$ to a different neighbour of $y$. Every multiplicity is at
most $1+2(D^{0.93}+1)\le D^{0.94}$. Put $w(Y)=\sum_{v\in Y}d(v)$ for
$Y\subseteq O$. From now on restrict $X$ to $O$.

\begin{lemma}\label{reserve}
There are $B\subseteq O$ and, for $I=O\setminus B$, distinct
vertices $y_x\in T_H\cap N_G(x)$ for $x\in I\cap X$, such that
\begin{enumerate}
\item $d_{B,F}(v)\le5\rho d(v)$ for all $v\in O$, and $p(y_x)\in B$
for every $x\in I\cap X$.
\item Let $Z\subseteq I$ satisfy $d_{Z,F^+}(v)\le16\varepsilon d(v)$
for every $v\in O$, and let $A$ be any subset of the vertices $y_x$.
If the set
\[
 B\cup Z\cup\bigl(\{y\in T_H:p(y)\in B\cup Z\}\setminus A\bigr)
\]
has even order, it can be partitioned into sets $Y$, each inducing a
connected graph of even order in $G$, with
\[
 w(Y\cap O)\le10^9D,\qquad \sum_{y\in Y\cap T_H}d(y)=o(D)
\]
uniformly over all sets in the partition.
\end{enumerate}
\end{lemma}

\begin{proof}
The construction proceeds in three stages. First we take a forest of paths
and attach chains to it. Next we join its components with paths whose
endpoints are well separated in the forest. Finally we attach the
vertices of $Z$ as leaves. In a subforest with prescribed degree
parities, a vertex of degree at most two with prescription one must
be a leaf. We ensure that enough such vertices remain to keep the
components small for \emph{every} permissible choice of $Z$ and $A$.

\medskip
Mark each $y\in T_H$ red independently with probability $1/3$.
For $x\in X$, call its red neighbours with $p(y)\ne x$ red
labels at $x$, and let $b_Y(x)$ count those with $p(y)\in Y$.
Each $x$ has at least $0.9\eta D$ eligible neighbours by
Lemma~\ref{region}. Thus we can ensure $b_O(x)\ge\eta D/5$
for every $x\in X$ and at most $2d(v)/5$ red neighbours at
every high $v$, by Chernoff and the local lemma with $O(D^2)$
dependencies.

Delete from $F^+$ all red virtual edges and all edges inside
$R$, obtaining $F_0$. Then
\begin{equation}\label{Fzero}
 d_{F_0}(v)\ge d(v)/5\qquad(v\in O).
\end{equation}
Outside $X$ it suffices to count real edges. Here $d_R(v)\le0.65d(v)$,
the exterior costs at most $\xi d(v)$ and small neighbours
cost at most $\eta D$ at high vertices and zero at low ones.
Inside $X$ there is no loss to $R$, and red labels cost at most
$2d(v)/5+o(D)$ edges, including $o(D)$ owned edges.

\medskip
We use the following consequence of Shmoys--Tardos
rounding~\cite{ST}. Suppose every vertex $u$ to attach has at
least $\rho d(u)/800$ eligible edges into a set partitioned
into groups. We can choose one edge per $u$ so that at each
group $C$ the sum of $d(u)$ over vertices assigned there is at
most $800/\rho$ times the number of eligible edges into $C$, plus $D$.

Indeed split one unit per $u$ equally over its eligible edges.
Each eligible edge carries load at most $800/\rho$. At each group order
the fractions by decreasing $d(u)$ and pack them into unit slots,
splitting fractions as needed. Only the last slot may be incomplete.
By Hall's theorem this fractional matching gives a matching of
the vertices to distinct slots containing their fractions. Each
chosen weight is at most the fractional load of the preceding
slot, except the first which costs at most $D$.

\medskip
We choose the initial reserve at random.
Include each vertex of $O$ independently in $B_0$ with probability
$\rho$. We may ensure simultaneously that
\begin{equation}\label{sample}
  d_{B_0,F_0}(v)\ge \rho d(v)/8,\qquad
  d_{B_0,F^+}(v)\le 3\rho d(v)\quad(v\in O),\qquad
  b_{B_0}(x)\ge\rho\eta D/8\quad(x\in X).
\end{equation}
Indeed the three sums before sampling have weights at least
$d(v)/5$, at most $(1+\zeta)d(v)$ and at least $\eta D/5$,
respectively. The maximum weight per trial is one at low vertices
and $D^{0.94}$ at high vertices, including the red-label rows
by the owner bound. Chernoff gives failure probabilities
$\exp(-\Omega(\rho d(v)))$ at low vertices,
$\exp(-\Omega(\rho D^{0.06}))$ at high vertices and
$\exp(-\Omega(\rho\eta D^{0.06}))$ for red labels. Each event
uses $O(D)$ trials and each trial occurs in $O(D^2)$ events
by the degree and ownership bounds, so the local lemma applies.

Fix a collection of vertex-disjoint paths in $F_0[B_0]$, allowing
singletons, and write $Y$ for their union. For this fixed collection
we can choose $S_Y\subseteq Y$
containing $R\cap Y$, with at most three consecutive chosen
positions per path, such that the following hold simultaneously
for all $v\in O$ and $x\in X$,
\begin{align}
 d_{Y,F_0}(v)\ge \rho d(v)/16\ &\Longrightarrow\
 d_{S_Y,F_0}(v)\ge d_{Y,F_0}(v)/50,\label{ports}\\
 b_Y(x)\ge \rho\eta D/16\ &\Longrightarrow\
 b_{S_Y}(x)\ge b_Y(x)/50.\label{redports}
\end{align}
On each path omit $R$ temporarily and mark the remaining positions
independently over all paths with probability $1/2$. Retain marks with no marked
neighbour in the shortened order, and include all positions in
$R$. Any run contains at most one retained mark and at most one
vertex of $R$ on either side of it, since $F_0[R]$ is edgeless.
For a tested row of weight $a$ with less than $a/50$ on $R$,
number positions consecutively on each shortened path.
The heaviest residue class modulo three has weight at least
$49a/150$. Its retention events are independent with probabilities
at least $1/8$, giving expectation at least $49a/1200>a/50$.
The same Chernoff and local lemma estimates apply since each
trial affects at most three positions.

\medskip
Take a maximal family of vertex-disjoint paths on $s$ vertices in
$F_0[B_0]$. It is nonempty since every vertex there has at least
$s$ distinct neighbours for large $D$ by~\eqref{sample} and the
multiplicity bounds. Let $P$ be the union of the paths and put
$U_0=B_0\setminus P$. Select $S_P$ as above. For each $u\in U_0$
with $d_{P,F_0}(u)\ge\rho d(u)/16$, choose an edge to $S_P$.
For $p\in S_P$ let $R_p$ be the vertices assigned to it.
By~\eqref{ports} each $u$ has at least $\rho d(u)/800$ choices,
so rounding with singleton groups gives
$w(R_p)\le(800/\rho)d_{B_0,F_0}(p)+D\le2401D$.

\medskip
We form the chains as follows.
Order $U_0$ with at most $s$ distinct earlier neighbours per
vertex. Indeed, recursively place an endpoint of a longest
remaining path last, using maximality of the path family.
Earlier neighbours account for at most $s$ edges at a low
vertex and $sD^{0.94}$ at a high one. By~\eqref{sample}, each
unassigned $u$ therefore has at least $\rho d(u)/32$ edges to
later vertices of $U_0$.

Group the possible successors into the sets $R_p$ and singletons
elsewhere. Split one unit per unassigned $u$ uniformly over
these later edges. A low vertex receives at most $64s/(\rho D)$,
since its predecessors are high and edges simple. A high vertex
receives at most
\[
 \frac{32s}{\rho}\left(\frac1t+2D^{-0.06}\right)=o(1)
\]
from low and high predecessors combined. Each $R_p$ contains
at most $2401D/t$ low and $4802$ high vertices, so each group
receives $o(1)$ units. In particular the total mass sent by any
set of unassigned vertices is its cardinality and each receiving
group has capacity one. Hall's theorem gives one later successor
per unassigned vertex, in distinct groups.

The order excludes cycles and each indegree is at most one.
Thus the successor edges partition $U_0$ into chains, including
singletons, ending in the sets $R_p$. Together with the attachment
edges and original paths these give a forest $T_0$ on $B_0$ with
one original path per component. Select $S_{U_0}$ on the chains
and put $S=S_P\cup S_{U_0}$. Each row in~\eqref{sample} has at
least half its weight on $P$ or on $U_0$, so~\eqref{ports}
and~\eqref{redports} give
\[
 d_{S,F_0}(v)\ge\rho d(v)/800\quad(v\in O),\qquad
 b_S(x)\ge\rho\eta D/800\quad(x\in X).
\]
Every vertex of $B_0\setminus S$ is outside $R$ and has degree
at most two in $T_0$. Each component $C'$ of $T_0[S]$ satisfies
\begin{equation}\label{extendedstar}
 w(N_{T_0}[C'])\le8000D .
\end{equation}
If confined to a chain its closed neighbourhood has at most six
vertices. Otherwise it meets an original path in a run of length
at most three. At each position $p$ of this run, the first chain
vertices form $R_p$. At most one chain continues beyond them,
by distinctness of successor groups, and contributes at most
three more vertices by the run bound. Including the two possible
path neighbours gives $5D+3(2401+3)D<8000D$.

\medskip
We now join the components.
For $u\notin B_0$ in $O$ choose an edge of $F_0$ to an anchor
$f(u)\in S$. Rounding with groups $C'$ bounds the assigned weight
at each $C'$ by $(800/\rho)(1+\zeta)w(C')+D$. Set $f(u)=u$ on $B_0$.

Partition $O$ by the component of $T_0$ containing the anchor.
Make a multigraph $Q$ on these classes from all edges of $F^+$
between distinct classes, including those deleted in forming $F_0$.
Every nontrivial cut in $Q$ has size at least $MD$. This follows
from Lemma~\ref{region} if both sides contain at least $D/20$
ordinary vertices. On a smaller side $U$ let $k$ count the high
vertices. We have $k\ge\lfloor s/2\rfloor$ since the side contains
an original path and every edge has a high endpoint. Of the
degree sum of the high vertices, at most $k|U|$ incidences are
internal real edges. Every internal virtual edge has its owner in
$U$, so the virtual edges contribute at most $o(D)k$ internal
incidences in total, even counting both ends. Thus the cut has size
at least $k((1-\zeta)D/2-D/20-o(D))\ge MD$.

Take as sets all $N_{T_0}[C']$, both ends together of each
edge of $T_0$ with both ends outside $S$, and singletons for uncovered positions.
Group the edges of $Q$ having an endpoint anchored in each set.
Since $N_{T_0}[C']\cap S=C'$, an anchor in $S$ belongs to just
one set. An anchor outside $S$ belongs to at most two, since it has
degree at most two and each nonsingleton membership uses an
incident edge. Hence an edge lies in at most four
groups. By~\eqref{extendedstar} and the anchor load, the group of
$C'$ has size at most
\[
 (1+\zeta)\bigl(8000D+(800/\rho)(1+\zeta)8000D+D\bigr)
 <10^8D/\rho .
\]
Other groups have size at most $4D$ since only positions in $S$
receive outside assignments.

Give every edge capacity $2/(MD)$. Summing cuts of the parts
verifies the partition condition of Lemma~\ref{connector}.
Each group has capacity at most $2\cdot10^8/(\rho M)<10^{-6}$.
Use two types of rows in that lemma.
\begin{itemize}
\item For each $v\in O$ count the edges with at least one endpoint in
$N_F(v)$ before passing to the classes. There are at most
$2D d(v)$ such edges.
\item For each $x\in X$ count the edges carrying a red label at $x$.
Count all edges with such a label, even those not incident
with $x$. There are at most $tD$ such edges, since each label occurs
on at most $t$ edges.
\end{itemize}
An edge occurs in at most $2D+t$ rows. Call the chosen tree edges
\emph{links} and let $U$ be their endpoints in $F^+$. Counting at
most two endpoints per link, the first rows give
\[
 d_{U,F}(v)\le 16q d(v)/M+O(\log D)\le \rho d(v)+O(\log D)
\]
with $q=10^6$. Put $B=B_0\cup U$. Since $\log D=o(t)$, this bound
and~\eqref{sample} give $d_{B,F}(v)\le5\rho d(v)$.
The second rows give at most $4qt/M+O(\log D)$ links carrying
red labels at each $x$, and hence at most that many distinct labels.

Realise each link $uv$ by the path $f(u),u,v,f(v)$ in $F^+$,
using the remembered edges and omitting consecutive repetitions.
Together with $T_0$ these paths form a tree on $B$. Indeed the
groups prevent different links from sharing an anchor, hence also
an endpoint. Internal vertices on these paths are outside $B_0$,
and contracting the components of $T_0$ leaves a subdivision
of the chosen tree of $Q$.

\medskip
The unused red labels allow us to choose the vertices $y_x$.
Only links can carry red labels. Each $x\in X\setminus B$
therefore has at least $b_S(x)-O(t)\ge\rho\eta D/1600\ge t$
unused red labels with owners in $S$. A label occurs on at most
$t$ lists, so Hall's theorem gives distinct $y_x$.

\medskip
For $Z,A$ as in the lemma, attach $Z$ as leaves to $S$ along
$F_0$-edges. Rounding gives load at each $C'$ at most
\[
 D+\frac{800}{\rho}\sum_{p\in C'} d_{Z,F^+}(p)
 \le D+\frac{12800\varepsilon}{\rho}\,w(C')\le3D
\]
by~\eqref{extendedstar} and $\varepsilon/\rho=10^{-12}$.
The resulting tree $T'$ on $B\cup Z$ uses no label in $A$.
Indeed the new edges are in $F_0$, and none of the selected red
labels occurred on a link.

\medskip
The degree parities will determine how to split the tree.
To $u\in B\cup Z$ give the bit
\[
 \ell(u)=1+|\{y\in T_H\setminus A:p(y)=u\}|\pmod 2 .
\]
The bits sum to zero modulo two by hypothesis. The parity
observation in Section~1 gives a spanning subforest of $T'$ with
degree parities $\ell$, allowing isolates. Let $J_*$ be the
anchors of link endpoints. Each vertex of $B_0\setminus(S\cup J_*)$
has degree at most two in $T'$ and bit one since it is outside $R$
and all omitted labels have owners in $S$. Thus it becomes a leaf.

Each component $W$ of $T_0[S\cup J_*]$ contains at most one anchor
in $J_*$. Two consecutive such anchors along a path in $W$ would
share a defining set, either by adjacency or because all intermediate
vertices lie in one component of $T_0[S]$. This precludes distinct
links, while the two anchors of one link lie in different components
of $T_0$. Thus $W$ consists of at most two components $C'$ and
possibly one additional vertex of degree at most two in $T_0$.
Its closed neighbourhood in $T_0$, including also all leaves of
$Z$ attached at $W$, has weight at most $2(8000+3)D+3D<17000D$.

In any component of the subforest of order at least three,
the nonleaves form a connected set lying in these $W$'s and
the interiors of link paths. Since each $W$ meets at most one
link path, the whole component lies in at most two such enlarged
neighbourhoods and one link path. Its weight is at most $10^9D$,
as is immediate also for isolates and pairs.

For every such component add all the nonomitted small vertices
owned by its members. Its order is even because the sum of the
bits in the component is zero modulo two. It induces a connected
subgraph in $G$. In fact every selected virtual edge with label
$y$ has $p(y)$ as one endpoint and can be replaced by the
two-edge path through $y$. Several such edges using the same $y$
are in the same component, so this replacement needs only one
copy of $y$. All other added vertices meet their owners directly.
The assertion here concerns connectivity. We will choose the
monochromatic forests inside these induced subgraphs separately.
Only $O(1)$ ordinary vertices in a component are high, and only
these own small vertices. The sum of the original degrees of the
added vertices is therefore $o(D)$, completing the proof.
\end{proof}

\section{Colouring the region}\label{sec:colour}
We first describe the constraints on the ordinary vertices that
remain outside the reserve. The main difficulty is to give every
vertex a suitable same-colour neighbour without making a cycle.
For example, suppose a centre $u$ has one potential leaf $x$ in
addition to the leaves we plan to give it. If $x$ is adjacent to no
other vertex of this colour, including $x$ or withholding it lets
us prescribe the parity at $u$. We prepare many such choices at
once and deal separately with the withheld vertices.

Lemma~\ref{rounds} supplies the initial partial colouring and the
pools of potential partners. We use Lemma~\ref{lem:residual} to colour
the high vertices left after a maximal pairing.

\subsection{Colouring constraints and palettes}
Colour the exterior of $H$ by criticality if nonempty. For $u\in O$,
let $L(u)$ consist of the colours in $[K]$ absent from the exterior
neighbours of the entire star $C_u$. Lemma~\ref{region} gives
$|[K]\setminus L(u)|\le \zeta d(u)$.

Fix the sets provided by Lemma~\ref{reserve}. We use the original
edges on $O=V(H)\setminus T$, writing $F=G[O]$, $I=O\setminus B$ and
$d(v)=d_G(v)$. Recall that $T_H=T\cap V(H)=\{y\in T:p(y)\in O\}$.
For each $x\in I\cap X$ we may choose whether to give $y_x$ the
colour of $x$ or leave it in the reserve. This lets us correct the
parity at $x$ after its colour is fixed.

\medskip
We record the colour constraints imposed by the small vertices.
For $u\in I$ put
\[
 D_u=p^{-1}(u)\ \cup\
 \begin{cases}
 \{y_u\} & (u\in X),\\
 \varnothing & (u\notin X).
 \end{cases}
\]
These sets of small vertices in $H$ are disjoint, since the $y_x$
are distinct with $p(y_x)\in B$. In a simple comparison graph $J$
on $O$ join $u$ to all other neighbours in $I$ of each $y\in D_u$.
For $u\in I\cap X$ also remove from $L(u)$ the colours on exterior
neighbours of $y_u$, obtaining $L'(u)$. Take $L'(u)=L(u)$ on
$I\setminus X$. Thus
\[
 |[K]\setminus L'(u)|\le 2\zeta d(u),\qquad
 \max_{u\in I}\sum_{y\in D_u}d_G(y)=o(D).
\]
Indeed only high vertices can have $D_u\ne\varnothing$, and one
extra small neighbour costs at most $t=o(D)$.

Orient each comparison away from the vertex $u$ that generated it,
choosing either direction in case of duplication. This gives
maximum outdegree at most $D^{0.94}t+t=o(D^{0.96})$. Every induced subgraph of $J$ thus has
average degree $o(D^{0.96})$, so there is an ordering in which each
vertex has at most $D^{0.96}$ earlier neighbours, obtained by repeatedly placing
a minimum-degree vertex last. Also
\[
 d_J(u)\le |N_G(u)\cap T_H|+o(D),
\]
since a small neighbour contributes at most one incoming comparison.
Since $d_F(u)+|N_G(u)\cap T_H|\le d(u)$, the graph
$F'=F\cup J$ has maximum degree at most $D+o(D)$ and
$d_J(u)\le 2\eta D$ for $u\in I\setminus X$. No low vertex is
incident with a comparison. We use $F'$ to test for colour
conflicts. Only edges of $F\setminus J$ may be monochromatic.

\medskip
We use two kinds of objects. A two-vertex object gives us a
centre and an optional leaf. A singleton has no head because its centre already has a
private choice in the reserve. An oriented edge $c\to x$ of $F[I]$
is allowed if $c\notin X$, $x\notin R$ and $cx\notin E(J)$.
Its tail is $c$ and its head is $x$. For each $c\in I\cap X$ also allow the singleton $c$ as a tail
without a head. Give each oriented edge weight one and each singleton weight
$D$.

An object is counted at $v\in I$ if its tail belongs to
$N_F(v)\setminus N_J(v)$ and its head, if any, is outside $N_{F'}[v]$.
The total weight $n_v$ of objects counted at $v$ satisfies
\begin{equation}\label{eligible}
 n_v\ge \beta D^2/4 \quad\text{for regular high $v\in I\setminus X$},
 \qquad
 n_v\ge Dd(v)/32 \quad\text{for low $v\in I$}.
\end{equation}
Indeed, by~\eqref{eligiblebase} there are at least $\beta D^2/2$ and
$Dd(v)/8$ induced paths $v,c,x$ in $G$ with $x\notin R$, respectively.
Discard those with $c\notin I$ or $vc\in E(J)$. At most
$(2\zeta+5\rho+6\eta)d(v)D$ paths are lost. Here we used the exterior
and reserve bounds and the fact that at a high $v\notin X$ there are
at most $\eta D$ small neighbours and at most $2\eta D$
comparisons, while both counts vanish at a low $v$.

For each remaining $c\in X$ at most $D$ paths charge the
singleton $c$, which has weight $D$. For $c\notin X$, require also $x\in I$ and neither
$cx$ nor $vx$ in $J$. These exclusions cost at most
$(2\zeta+5\rho+5\eta)D$ choices per $c$, even when $x$ ranges over
vertices of $X$, since we use only the comparison degrees of $v$
and $c$. For $c\notin X$ the surviving paths give distinct oriented edges.
This proves~\eqref{eligible} by the choices of the constants.

\medskip
We group certain exceptional vertices by their neighbourhoods.
Let $E$ be the set of exceptional high vertices of $I\setminus(R\cup X)$.
Put $N_v=N_G[v]$.
For every $v\in E$,
\[
 |N_v|\ge (1-2\delta^2)D,\qquad
 |\{u\in N_v:|N_G[u]\setminus N_v|>\delta D\}|\le\delta D.
\]
Indeed $d(v)(D+2-d(v))\le P_G(v)<\delta^2D^2$ by~\eqref{union}.
A vertex $u\in N_v$ is \emph{typical at $v$} if
$|N_G[u]\setminus N_v|\le\delta D$. If $u\in E$ is
typical at $v$, then $|N_u\triangle N_v|\le3\delta D$.

For each $v\in E$ with $|N_v\cap E|\ge D/10$ take the set of
members of $E$ typical at $v$. Choose a maximal disjoint family
of these sets. Assign each still uncovered such $v$ to one chosen
set intersecting its own. Every member of the resulting group has
closed neighbourhood within symmetric difference $6\delta D$ of
the original centre's, by the triangle inequality. The chosen sets together with
their assigned vertices give disjoint groups $A$ satisfying
\[
 |A|\ge D/11,\qquad |A\setminus N_v|\le \delta D\quad(v\in A).
\]
In fact each $u\in A\setminus N_v$ sends at least $D/2$ edges into
$N_v$, since $|N_u\triangle N_v|\le12\delta D$, and all those edges
count towards $P_G(v)$.

The lower bound on $|A|$ follows from the initial $D/10$ members
of $E$ in the centre's closed neighbourhood, of which at most
$\delta D$ were atypical. Also $|A|\le D+1+\delta D<2D$.

Write $E_*$ for the ungrouped vertices of $E$. For $v\in E_*$ let $T_v$
consist of the typical neighbours in $I\setminus(R\cup E)$ not
joined to $v$ in $J$. Then
\begin{equation}\label{typical}
 |T_v|\ge0.24D,\qquad |N_G(u)\cap E|\le D/10+\delta D
 \quad (u\in T_v).
\end{equation}
Indeed $|N_v\cap E|<D/10$, $d_R(v)\le0.65D$, and the atypical
vertices, the exterior, $T,B$ and $N_J(v)$ cost at most
$(\delta+2\zeta+3\eta+5\rho)D$ more vertices. The second bound
is immediate from typicality.

\bigskip
Let $Q$ be the regular high vertices in $I\setminus(R\cup X)$ and
put
\[
 S=\{v\in Q:e((F\setminus J)[N_{F'}(v)\cap Q])<\nu D^2\}.
\]
For $v\in S$ write $H_v=F'[N_{F'}(v)\cap S]$.
Then $e(H_v)\le(1+o(1))\nu D^2$, since the orientation of $J$
accounts for only $o(D^2)$ further edges. We treat $S$ first.
Vertices of $Q\setminus S$ can wait, thanks to repeated colours
created in their neighbourhoods in advance.

Put $a_i=2^{-i}a$ and let $k$ be the first index with
$a_k\le\varepsilon$. Thus $a_k>\varepsilon/2$ and $k$ is fixed.
Choose pairwise disjoint subsets of $[K]$ as follows.
\begin{itemize}
\item Two initial palettes of $\lfloor aD\rfloor$ colours each
serve $Q$ and $X\cap I$ respectively. We call them prefix palettes.
\item Early batch $i$ has $\lfloor a_iD\rfloor$ colours for $0\le i\le k$.
\item Three late batches have $\lfloor\varepsilon D\rfloor$ colours each,
two for high vertices and one for low vertices.
\item A reserve of $\lceil\gamma D\rceil$ colours serves the final blocks.
\end{itemize}
These sets fit since $4a+3\varepsilon+\gamma<1$.
Each batch colour specifies a single round of disjoint allowed
objects, with no edges of $F'$ between different objects in that
round. A vertex $v\in I$ \emph{qualifies} if the colour is in $L'(v)$,
$v$ is not an endpoint in the round and among its $F'$-neighbours
exactly one is an endpoint in the round, a tail joined to $v$
by an edge of $F\setminus J$.

\subsection{A partial colouring}
An exceptional vertex may be the head of an object. Whether it
needs a partner is known only after its round. We prepare a pool
$P_i$ for heads left unused by batch $i<k$, and a pool $P_*$
for vertices outside the rounds. Write $U_i$ for the set of endpoints in batch $i$, counting also
the singleton tails. The following lemma controls the whole of
$U_i\cup P_i$. This allows any subset of $S\cap(U_i\cup P_i)$ to pass to the
next batch.

\begin{lemma}\label{rounds}
We can choose a partial colouring of a set $P\subseteq Q\cup(X\cap I)$
using the prefix palettes, objects for all rounds, and pools
$P_*,P_i\subseteq I\setminus(R\cup E)$ $(0\le i<k)$
with the following properties.
\begin{enumerate}
\item All colours at prefix vertices and round endpoints respect
$L'$. No vertex belongs to two objects or to both $P$ and an
object. The pools are disjoint from one another, from $P$ and
from all endpoints. Each prefix colour induces in $F'$ a matching, allowing
isolated vertices only for the $X$ palette, with all matching
edges in $F\setminus J$.
\item At each $v\in Q\setminus S$, and at each $v\in X\cap I$
with $d_{X\cap I,F'}(v)\ge0.005D$, at least $\sigma D$ distinct
prefix colours each occur at least twice in $N_{F'}(v)$.
\item Every $v\in Q$ qualifies in at least $ca_iD$ rounds of
each early batch $i$ and $c\varepsilon D$ rounds of each late
high batch. Each low vertex in $I$ qualifies in a low round.
\item Write $U_{\rm late}$ for all endpoints in the three late
batches. For $v\in O$ and $0\le i\le k$,
\[
 d_{U_i,F^+}(v)\le2a_i d(v),\qquad d_{U_i,F'}(v)\le2a_iD,\qquad
 d_{U_{\rm late},F^+}(v)\le5\varepsilon d(v).
\]
\item For $0\le i<k$ and $v\in S$,
\begin{equation}\label{eq:envelope}
 |V(H_v)\cap(U_i\cup P_i)|\le32a_iD,\quad
 e(H_v[U_i\cup P_i])\le1024\nu a_i^2D^2.
\end{equation}
Induced subgraphs here use the intersection with their vertex set.
\item Put $\Pi=P_*\cup\bigcup_{i<k}P_i$. For $v\in E_*$,
\begin{align}
 |T_v\cap P_*|&\ge0.11D,\qquad |T_v\cap P_i|\ge3a_iD\quad(i<k),
 \label{eq:partnerlower}\\
 |N_v\cap\Pi|&\le0.6|N_v\setminus(R\cup E)|+0.005D .
 \label{eq:partnerupper}
\end{align}
\end{enumerate}
\end{lemma}
\begin{proof}
Independently at each vertex of $I$ choose at most one mark.
At $u$, for each round colour in $L'(u)$ give each of the
two roles (tail and head) probability $1/(2D)$. We may assign a
role even if it cannot be used at $u$. For $u\in Q$ or $u\in X\cap I$
give each colour in $L'(u)$ from its own prefix palette probability
$1/(2D)$ as well. At a vertex in $I\setminus(R\cup E)$
include the mutually exclusive alternatives $P_*$ with probability
$1/2$ and $P_i$ with probability $20a_i$ for each $i<k$.
Give the remaining probability to no mark. This is feasible since
$1/2+20\sum_{i<k}a_i+a/2+\sum_{i\le k}a_i+3\varepsilon<1$.

In a round take every allowed object
with the prescribed marks and no additional mark of this round
in the union of the closed $F'$-neighbourhoods of its endpoints.
Two distinct selected edges cannot share an endpoint or have
adjacent endpoints, by the exclusion of additional marks.
A singleton has its tail in $X$, which cannot be the tail of a
two-vertex object, and a head mark cannot also be a tail mark.
For each prefix colour consider the components of $F'$ on the
vertices marked with it. Retain the two-vertex components whose
edge is outside $J$, and for the $X$ palette also retain the
one-vertex components. This gives the first assertion.

\medskip
For a qualification test at $v$, the candidates are the objects
counted in~\eqref{eligible}, with the weights defined there.
For a prefix test at $v\in Q\setminus S$ take as candidates
the edges of $F\setminus J$ within $N_{F'}(v)\cap Q$.
For a prefix test at $v\in X\cap I$ as in the second assertion,
take all pairs in $N_{F'}(v)\cap X\cap I$ not joined in $J$,
whether or not adjacent in $F$. Give prefix candidates weight one.
In either prefix test the total weight $n$ is at least $\nu D^2$,
since $J$ contributes $o(D^2)$ edges on these neighbourhoods.
For qualifications use $n=n_v$.

Fix one test at one vertex for one palette of size $r$.
For colour $g$ consider only candidates all of whose vertices
allow $g$, also requiring $g\in L'(v)$ for a qualification.
Each candidate loses at most $6\zeta D$ colours. Summing lost
weight over the colours gives at most $6\zeta Dn$. Thus at most
$12\zeta D<r/2$ colours retain weight less than $n/2$, even in batch $k$.
For each colour $g$ let $A_g$ indicate that some candidate still
available for $g$ receives its prescribed marks. Let $B_g$ indicate that such a marked candidate exists
with an extra mark of colour $g$ outside that candidate but in
the closed $F'$-neighbourhood of $v$ or of one of its vertices.
For a round either role counts as an extra mark.
Thus $B_g\le A_g$ and $A_g-B_g=1$ certifies success.

Write $\mu=rn/D^2$. A candidate of weight $w$ receives its marks
with probability between $w/(4D^2)$ and $w/D^2$.
Given these marks the probability of no extra mark is at least
$(1-1/D)^{3(2D+1)}\ge e^{-10}$ for large $D$.
For a fixed colour such clean events are disjoint. In a round
there is then just one marked tail next to $v$ and the marks
around it determine its object. For a prefix colour there are
just two marked neighbours of $v$, determining the pair.
In particular on a clean event there cannot be a second, spoiled
candidate of the same colour, so $B_g=0$. Consequently, with $\theta=e^{-10}/16$,
\[
 \mathbb E\sum_g A_g\le\mu,\qquad
 \mathbb E\sum_g(A_g-B_g)\ge\theta\mu.
\]

\medskip
The clean-event indicators need not be increasing. We apply
Chernoff bounds to $\sum_g A_g$ and $\sum_g B_g$ separately,
using negative association~\cite{JP}. To see this, represent a
vertex's mark by its vector of zero-one indicators, one coordinate
per possible mark. At most one coordinate is one. Two increasing
functions of disjoint sets of coordinates have nonpositive covariance,
since subtracting their respective values at zero leaves nonnegative
functions whose product vanishes. Independent unions preserve this
property by conditioning on one vector at a time. Indeed the two
conditional means are again increasing functions of disjoint
coordinates of the remaining vectors.

Within each family the indicators are increasing functions of
disjoint coordinate sets for different colours. The covariance
inequality holds for decreasing functions as well. Applying it to
the exponential factors successively, for $Y_g=A_g$ or $Y_g=B_g$
and any real $z$ we obtain
\[
 \mathbb E\exp\Bigl(z\sum_gY_g\Bigr)
 \le\prod_g\mathbb E e^{zY_g}
 \le\exp\Bigl((e^z-1)\sum_g\mathbb E Y_g\Bigr).
\]
Since both means are at most $\mu$, the probability of a deviation
of at least $\theta\mu/4$ in either sum is $\exp(-\Omega(\mu))$.
Outside these events there are at least $\theta\mu/2$ successes.
Using $r\ge a_iD/2$ or $r\ge\varepsilon D/2$ and~\eqref{eligible}
gives at least $\theta\beta a_iD/16$ early qualifications and
$\theta\beta\varepsilon D/16$ late ones at each tested high vertex.
The bounds for a prefix and for a low vertex are respectively
$\theta a\nu D/4$ and $\theta\varepsilon d(v)/128$. These imply
the assertions since $d(v)>t$ on $I$.

\medskip
For upper bounds count even discarded marks. The probabilities
for batch $i$ and for the late batches together are bounded by
$a_i$ and $3\varepsilon$. With $\Delta(F')\le D+o(D)$ and
$d_{F^+}(v)\le(1+\xi)d(v)$, Chernoff gives part 4 with failure
probability $\exp(-\Omega(D^{0.06}))$ at high vertices and
$\exp(-\Omega(d(v)))$ at low vertices, using multiplicities at
most $D^{0.94}$ and one, respectively.

For $i<k$ the vertices marked for batch $i$ or pool $P_i$ are sampled
independently with probabilities at most $21a_i$. In $H_v$ the
expected number of such vertices is at most $(21+o(1))a_iD$,
and they span in expectation at most
$(441+o(1))\nu a_i^2D^2$ edges. The size bound in~\eqref{eq:envelope}
follows by Chernoff. For the edge bound, changing one of at most
$2D$ independent trials changes at most $2D$ edges. The bounded
differences inequality applied with deviation $\Omega(\nu a_i^2 D^2)$
gives an exponent of order at least $\nu^2a_i^4D$.
Both failure probabilities are $\exp(-\Omega(D))$ since the
parameters are fixed. Finally~\eqref{typical} gives expected pool
counts of at least $0.12D$ and $4.8a_iD$ in~\eqref{eq:partnerlower},
and the probability of membership in $\Pi$ is below $0.51$.
Chernoff gives the same failure bound for part 6.

All tests use trials within distance three in the simple graph
underlying $F^+\cup J$, of maximum degree $O(D)$. There are a
constant number of tests per vertex and hence $O(D^6)$ dependencies
per test. All failure probabilities are smaller than $D^{-15}$ for
large $D$, so the local lemma applies.
\end{proof}

\subsection{Colouring the remaining vertices}
Unused main colours bound clique sizes. This allows us to finish
from separate lists of arbitrarily small positive linear size.

\begin{lemma}\label{lem:residual}
Fix positive constants $b,\alpha$. Let $\Gamma$ be a graph of maximum degree
at most $2D$, and let $J_1\subseteq \Gamma$ have an ordering with at most
$D^{0.96}$ earlier neighbours per vertex. Suppose every vertex $v$ has
a set $A(v)\subseteq[D+1]$ of size at least $\alpha D$, with
$A(u)\cap A(v)=\varnothing$ on every edge of $\Gamma\setminus J_1$.
Give $v$ two lists $L_1(v),L_2(v)$, each of size at least $bD$,
from two disjoint palettes of at most $D+1$ colours each.
For sufficiently large $D$ there is a proper colouring of $\Gamma$
from the lists $L_1(v)\cup L_2(v)$.
\end{lemma}
\begin{proof}
Put $h=\lceil D^{0.98}\rceil$ and $m=D/h$.
Partition the first palette as evenly as possible into $h$ groups.
A group is good at $v$ if it contains at least $bm/2$ members of
$L_1(v)$. There are at least $bh/4$ good groups at $v$, since
each group has size at most $2m$ and the other groups account
for at most $bD/2$ list entries.

Each vertex independently chooses a uniformly random good group.
Set aside every vertex choosing the same group as some earlier
$J_1$-neighbour. We can ensure at once that for every vertex $v$,
\begin{enumerate}
\item at most $16m/b$ neighbours of $v$ in $\Gamma$ choose any one group,
\item fewer than $bD/2$ neighbours of $v$ in $\Gamma$ are set aside.
\end{enumerate}
For the first assertion the expectation per group is at most $8m/b$,
so Chernoff's bound gives failure probability $\exp(-\Omega(m))$.
For the second, expose choices in the given ordering. At each step,
conditionally on the past, the probability of being set aside is at
most $p=4D^{0.96}/(bh)=o(1)$, since only earlier choices are forbidden.
For any $k$ specified neighbours, condition up to the last of
them in the ordering, just before its choice. The event for the
first $k-1$ is measurable then, so iteration gives probability
at most $p^k$ that all $k$ are set aside. A union bound with $k=\lceil bD/2\rceil$ gives at most
$2^{2D}p^k=\exp(-\Omega(D))$. Each test uses trials at distance at
most two from $v$ in $\Gamma$. The local lemma applies since there are
only $O((h+1)D^4)$ dependencies per test and $m\sim D^{0.02}$.

Within a group the vertices not set aside induce no edge of $J_1$.
In every clique among them the sets $A(v)$ are therefore pairwise
disjoint. Its size is at most $(D+1)/(\alpha D)$, so these graphs
are $K_r$-free for the fixed $r=\max\{4,\lfloor2/\alpha\rfloor+1\}$.
Molloy's theorem~\cite{Molloy}, applied with degree
bound $\lceil16m/b\rceil$ (adding a disjoint star if needed),
gives list chromatic number $O_{r,b}(m\log\log m/\log m)<bm/2$.
Here $r$ is independent of $D$ and $m$ tends to infinity.
Colour these vertices properly from their first lists restricted
to their own groups. Different groups use disjoint colours. The vertices set aside have induced
maximum degree less than $bD/2$, so the second lists suffice greedily.
\end{proof}

\section{Proof of Theorem~\ref*{critical}}\label{sec:main}
Fix the choices in Lemma~\ref{rounds} and put
\[
 U=U_{\rm late}\cup\bigcup_{i=0}^k U_i,\qquad W=I\setminus(P\cup U).
\]
Write $\mathcal M$ for the main palette, consisting of all colours
except the three late batches and the final $\lceil\gamma D\rceil$
reserve colours. In particular the prefix colours and the early batch
colours belong to $\mathcal M$. They can be reused locally once the
early rounds are complete.

Throughout the colouring of $I$ we use the lists $L'$ and separate
all pairs in $J$ that have both ends coloured. Within $F$ we seek
monochromatic degree of parity
\[
 1-\mathbf 1_{\{v\in R\}}\pmod 2\qquad(v\in I\setminus X).
\]
Either parity is allowed on $I\cap X$. The prefixes already satisfy
these rules on their vertices. We postpone a set $Z$ of vertices
to the final block step. The following table records the roles of
vertices in $I$. Its last four rows partition
$I\setminus(X\cup R)$.
\begin{center}
\small
\begin{tabular}{@{}ll@{}}
\toprule
Vertices & Treatment when not already used or postponed\\
\midrule
$X\cap I$ & Either parity, corrected with a private leaf\\
$R\cap I$ & Even degree before the small vertices return\\
$E$ & Matched within a group or to a reserved partner\\
$S$ & Clients in early batches\\
$Q\setminus S$ & Maximal pairs, then clients in two late batches\\
Low vertices in $I$ & Clients in the last batch\\
\bottomrule
\end{tabular}
\end{center}

\medskip
Pair $E_*\cap W$ to distinct partners in $P_*$ using the sets $T_v$.
Hall's condition follows by counting incidences, since each vertex
on the left has at least $0.11D$ choices and each on the right is
a choice at most $D/10+\delta D$ times. Likewise, for any subset of
$E_*\cap U_i$ with $i<k$, we can choose distinct partners in $P_i$.
Each vertex on the left has at least $3a_iD$ choices and each
potential partner has at most $2a_iD$ neighbours in $U_i$
by part~4 of Lemma~\ref{rounds}.
Only the unused heads in $E_*$ will need the latter choices,
made after batch $i$. The pools are disjoint, so all specified
pairs can be kept for colouring together later.

\medskip
The following rule applies to each batch.
Suppose a set of uncoloured vertices outside the endpoints of a
batch, all outside $R\cup X$, has a proper colouring in $F'$ from
its qualifying colours for the batch. Call these vertices the
clients of this batch. Give them the indicated colours, and give
every tail its round colour. For each oriented object $u\to x$,
let $n(u)$ count clients adjacent to $u$ in $F$ that received its
colour. Give $x$ the same colour precisely when
\[
 n(u)\not\equiv 1-\mathbf 1_{\{u\in R\}}\pmod 2 .
\]
Call a head that receives no colour an unused head.
By qualification each client sees exactly one tail of its colour
in $F$ and no other endpoint of that colour in $F'$. A coloured
head is outside $R$ and agrees only with its tail. Thus the
colour classes in this batch are disjoint unions of stars, allowing
singletons, with the required parity at every vertex outside $X$.
There is no monochromatic comparison. Here we used separation of
the objects in each round, properness on the clients and the fact
that a singleton tail belongs to $X$.

\medskip
As clients of batch zero take the vertices of $S\cap W$ except the
partners already selected from $P_*$ and all members of
$\bigcup_{i<k}P_i$. After using batch $i<k$, pair the unused heads
in $E_*$ to distinct partners in $P_i$ as above. The clients of
batch $i+1$ consist of the unused heads of batch $i$ belonging to $S$
and the vertices of $S\cap P_i$ not selected as partners.
In particular the clients are still uncoloured and are disjoint
from the endpoints of their own batch. The batches use disjoint
colours, also distinct from both prefixes. Thus an unused head can
become a client without disturbing the earlier batch.

For completeness, the proper list colourings needed here follow
from Vu's theorem~\cite{Vu}. For batch zero take the degree bound
$m=2D$, and for batch $i+1$ take $m=\lceil32a_iD\rceil$.
The graph induced in $F'$ on the clients has maximum degree at
most $m$ and every neighbourhood contains at most $\nu m^2$ edges.
For the first assertion in batch zero use $\Delta(F')\le D+o(D)$,
and for the second use the bound on $e(H_v)$. Both assertions
in later batches follow from~\eqref{eq:envelope}, since the
clients lie in $S\cap(U_i\cup P_i)$. Hence the list chromatic
number is at most $Cm/\log(1/\nu)$, adding a disjoint star if
needed. For large $D$, the choice of $\nu$ gives
\[
 \frac{2CD}{\log(1/\nu)}<caD,\qquad
 \frac{C\lceil32a_iD\rceil}{\log(1/\nu)}< c a_i D/2=c a_{i+1}D .
\]
These are within the list sizes in Lemma~\ref{rounds}, for every
choice of unused heads and partners.

Write $Z_{\rm end}$ for the unused heads of batch $k$ and
postpone them. Outside $Z_{\rm end}\cup U_{\rm late}$ every
uncoloured member of $S$ is now a designated partner. Unused heads of batches $i<k$ outside $S$ are
handled according to their vertex type below, including the pairs
already specified for $E_*$.

\medskip
Within each group $A$ retain just the still uncoloured vertices
outside $U_{\rm late}$ that have not been postponed. At most
$|A\cap U|$ vertices were lost, since $E$ is disjoint from $P$,
the clients and all pools. For any $v\in A$,
\[
 |A\cap U|\le 1+d_{U,F^+}(v)+|A\setminus N_v|
 \le 1+(4a+5\varepsilon+\delta)D.
\]
Thus each retained set has size at least $D/12$.
From each odd retained set postpone one vertex chosen uniformly
and independently across sets. We can ensure the resulting set
$Z_0$ satisfies
\[
 d_{Z_0,F^+}(v)\le 8\varepsilon d(v)\qquad(v\in O).
\]
Indeed the expectation is at most $12d_{F^+}(v)/D$ and the
independent summands are bounded by $D^{0.94}$ at high vertices
and by one at low vertices. Chernoff's bound gives failure
probability $\exp(-\Omega(D^{0.06}))$ or $\exp(-\Omega(d(v)))$,
respectively. Each group has size at most $2D$, giving $O(D^3)$
dependencies per test, so the local lemma applies.

The remaining part of each group has even size at least $D/12-1$
and minimum degree in $F\setminus J$ greater than half its size,
since $|A\setminus N_v|\le\delta D$ and $d_J(v)\le2\eta D$ there.
It has a perfect matching. Indeed any two unmatched vertices of a
maximum matching would have degree sum exceeding twice the number
of matched edges, giving an augmenting path of length three.
Use these matching edges as pairs.

\medskip
We now turn to $R$ and the prescribed pairs.
Put
\[
 I^\circ=I\setminus(U_{\rm late}\cup Z_0\cup Z_{\rm end}).
\]
All subsequent main-palette steps and all clients of late batches
are restricted to $I^\circ$. In particular, the restriction applies
also to low vertices. All the prescribed pairs lie in $I^\circ$.
The partners from pools lie outside $U$, their mates are in $W$
or are unused heads from batches $i<k$, and the internal pairs
were chosen after both postponements. Use a common set of $\lceil0.97D\rceil$
colours of $\mathcal M$ outside the prefixes and early batches.
Colour the still uncoloured members of $R\cap I^\circ$ properly in $F'$
by greedy list colouring. This is possible since
$d_R(v)\le0.65d(v)$ and $d_J(v)\le2\eta D$ on $R$.
They now have monochromatic degree zero in $F$.

Give each of the specified pairs a common colour from the same
set, avoiding the colours of all earlier $F'$-neighbours of either
end. For an internal pair $v,u$ from a group $A$, the union
$N_v\cup N_u$ has size at most $D+1+12\delta D$. It contains both
ends of at least
\[
 (D/12-1)/2-\delta D\ge D/25
\]
pairs, since $|A\setminus N_v|\le\delta D$. Each pair costs at most one colour. Thus at most
$1+(0.96+12\delta)D$ colours in our set can be lost to earlier
vertices in this union.

For a pair $v,u$ with $v\in E_*$ and $u\in T_v$, put
$q_v=|N_v\cap(R\cup E)|\le0.75D$. Earlier vertices of $I$ using this
set of colours lie in $R\cup E\cup\Pi$. By~\eqref{eq:partnerupper}
at most
\[
 q_v+0.6(D+1-q_v)+0.005D\le0.905D+1
\]
of them lie in $N_v$, and $N_u$ adds at most $\delta D$ more.
For both kinds of pairs the lists and comparisons cost at most
$(4\zeta+4\eta+\delta)D$ further colours. Both vertices of an
internal pair lie outside $X$. For an external pair, even if
$u\in X$, typicality at $v$ gives
$d_T(u)\le |T\cap N_v|+|N_u\setminus N_v|\le(\eta+\delta)D$ and hence
$d_J(u)\le(2\eta+\delta)D$. Both totals are less than $0.97D$.
The pair colours therefore exist, each end agreeing just with
its partner in $F$ and with no comparison neighbour.

\medskip
Greedily colour the still uncoloured vertices of $X\cap I^\circ$ from
$\mathcal M$, avoiding all earlier $F'$-neighbour colours. If
$v$ has fewer than $0.005D$ neighbours in $X\cap I$ in $F'$,
the number of colours lost to earlier vertices and its list is at most
\[
 \lceil0.97D\rceil+4aD+0.005D+2\zeta D<|\mathcal M|.
\]
Here $4aD$ accounts for the two prefixes and all early batches.
Otherwise the prefix already supplies at least $\sigma D$ repetitions
in $N_{F'}(v)$. Consequently at most
$D+o(D)-\sigma D+2\zeta D$ colours are lost. This too is less
than $|\mathcal M|$, since
\[
 |\mathcal M|\ge(1-\gamma-3\varepsilon)D .
\]
These new vertices are isolated in their colour in $F$, as permitted
on $X$.

\medskip
We next look for pairs among the uncoloured high vertices.
Every vertex of $E_*\cap I^\circ$ was paired or used in an early
round, and the same holds for each grouped vertex in $I^\circ$.
Every member of $S\cap I^\circ$ was coloured in the prefix, as
an early endpoint, as an early client or as a partner. Thus all uncoloured high vertices of $I^\circ$ belong
to $Q\setminus S$. Repeatedly take
two of these high vertices joined in $F\setminus J$ and give them
a common colour of $\mathcal M$ allowed by both lists and absent
from the already coloured $F'$-neighbours of both ends. Stop when
there is no such choice. Each operation adds an isolated edge
to one colour class in $F$.

Let $V_0$ be the remaining uncoloured high vertices under consideration.
For $v\in V_0$ put
\[
 A(v)=(L'(v)\cap\mathcal M)\setminus
 \{\text{colours of already coloured $F'$-neighbours of $v$}\}.
\]
The prefix repetitions persist throughout the pairing process.
In fact, if $m_v$ neighbours in $F'$ have already been coloured,
they use at most $m_v-\sigma D$ distinct colours, since the
repeated colours are distinct and none of their occurrences has
been removed. As $m_v\le D+o(D)$ and
$\gamma+3\varepsilon+2\zeta<\sigma/2$, we have
\[
 |A(v)|\ge|\mathcal M|-2\zeta D-\bigl(D+o(D)-\sigma D\bigr)
 \ge \sigma D/2 .
\]
By maximality these sets are disjoint across $(F\setminus J)[V_0]$.
Apply Lemma~\ref{lem:residual} to $\Gamma=F'[V_0]$ and $J_1=J[V_0]$
with the comparison ordering fixed above, taking the parameters
of that lemma to be $\alpha=\sigma/2$ and $b=c\varepsilon$.
The two lists at each $v$ are its qualifying colours in the first
and second late batches. This gives a proper colouring of the
clients for these batches. Each still uncoloured low vertex of
$I^\circ$ can use any qualifying colour from the third late
batch, since low vertices are independent in $F'$.

Use the three late batches by the same rule as the early ones,
each with the clients assigned to its own colours. Postpone all
unused late heads, calling their set $Z_{\rm late}$. The
postponed set is exactly $Z=Z_0\cup Z_{\rm end}\cup Z_{\rm late}$.
In particular
\[
 d_{Z,F^+}(v)\le(8\varepsilon+2a_k+5\varepsilon)d(v)
 \le15\varepsilon d(v)\qquad(v\in O).
\]
All vertices of $I\setminus Z$ are now coloured. Each colour
induces a forest there. The batches and prefixes used disjoint
palettes and gave stars or singletons. Reusing a colour added
only isolated edges or vertices, by avoidance in $F'$.
The specified parities hold outside $X$, and no edge in $J$ between
coloured vertices is monochromatic.

\medskip
We can now attach small vertices as leaves.
For each $y\in T_H$ with $p(y)\in I\setminus Z$, give $y$ the
colour of $p(y)$. The definitions of $J$ and $L'$ ensure that
this colour occurs exactly once among its coloured neighbours,
including the exterior. Since small vertices are independent,
this only attaches leaves to the monochromatic forests. The
vertices of $I\setminus Z$ gaining an odd number of monochromatic
leaves are precisely those in $R\cap(I\setminus Z)$. Thus every coloured ordinary vertex
outside $X$ now has odd monochromatic degree.

For every $x\in X\cap(I\setminus Z)$ whose monochromatic degree
is even, give $y_x$ the colour of $x$. The vertices $y_x$ are
distinct and still uncoloured since $p(y_x)\in B$. Again the
definitions of $J$ and $L'$ make each one a leaf attached only
to $x$ in its colour. If $x$ was postponed, leave $y_x$ uncoloured.
This finishes all parity corrections on the coloured part of $H$,
which has even order by the handshaking lemma.

\medskip
The uncoloured set consists of $B\cup Z$ and their assigned small
vertices, minus the $y_x$ just used. It has even order since $H$
does. By Lemma~\ref{reserve} it partitions into connected even
blocks $Y$ with
\[
 \sum_{v\in Y\cap O}d(v)\le10^9D,\qquad
 \sum_{y\in Y\cap T_H}d(y)=o(D).
\]
Thus $|Y|=o(D)$ uniformly, since $d(v)>t$ for $v\in O$.
We need only $|Y|/2$ colours for each block in isolation. Indeed,
by Scott's perfect forest theorem~\cite{Gutin,Scott} the connected
even graph $G[Y]$ admits a partition into induced odd trees.
For completeness, the tree parity observation gives a spanning
subgraph with all degrees odd. Choose one with fewest edges.
It contains no cycle, since all edges of a cycle could be removed.
If a component had a chord in $G[Y]$, replacing the path between
the chord ends by the chord would preserve the degree parities
and strictly reduce the number of edges. Thus every component
is an induced odd tree, with at least two vertices.

On the blocks form a multigraph of the edges between distinct
blocks that have a small endpoint. Orient each away from the block
containing its small endpoint. The second degree bound gives
maximum outdegree $o(D)$, hence an order in which every block has
only $o(D)$ such edges to earlier blocks, counting multiplicities.
Indeed each induced subgraph has average degree $o(D)$, so we can
successively place a vertex of minimum degree last.

Process the blocks in this order. Within each $Y$ give the induced
odd trees distinct colours from the final $\lceil\gamma D\rceil$
reserve colours. Exclude all colours seen on neighbours of $Y$ in
the exterior of $H$ or in earlier blocks. The edges with a small endpoint to earlier blocks cost
$o(D)$ in total at $Y$, as do exterior edges at small vertices
of $Y$. Thus the number of forbidden reserve colours plus the
number needed is at most
\begin{align*}
 |Y|/2+o(D)+
 \sum_{v\in Y\cap O}\bigl(2\zeta d(v)+d_{B,F}(v)+d_{Z,F}(v)\bigr)
 &\le o(D)+10^9(2\zeta+5\rho+16\varepsilon)D\\
 &<\gamma D.
\end{align*}
Here $10^9(2\zeta+5\rho+16\varepsilon)<10^{-4}\gamma$,
and $\gamma$ is fixed before $D$ grows. Before the blocks were processed, the coloured part of $H$
used no reserve colours. Hence
no monochromatic edge joins a block to another block or to the
previously coloured part, and no monochromatic edge joins $H$ to
its exterior. Every colour now induces an odd forest in $G$,
contradicting criticality.
\hfill$\square$

\section{Proof of Theorem~\ref*{two}}\label{sec:two}
We introduce new notation and set $L=D^{9/10}$. For $A$ a set of at least
two high vertices, call $B_y=N(y)\cap A$ the trace of $y$.
Call $y$ eligible if $3\le d(y)\le t$ and $|N(y)\setminus A|\le1$,
where $t=\lceil(\log D)^2\rceil$. We prove Theorem~\ref{two}
by showing that each of the two degree ranges below contributes
strictly fewer than $L(|A|-1)$ eligible vertices.

\subsection{Vertices of degree three}
Suppose some $A_0$ has at least $L(|A_0|-1)$ eligible cubic
vertices. For each eligible cubic $y$
join two of its neighbours in $A_0$ by an edge labelled $y$.
Lemma~\ref{pair} gives simplicity. A maximum cut retains at least
half the edges, hence at least $k|A_0|$ for $k=L/4$. Repeatedly
deleting vertices of degree below $k$ leaves a nonempty bipartite
graph. Take a connected component $H$, put $A=V(H)$, $n=|A|$ and
write $Y$ for its edge labels. Thus $k\le\delta(H)\le\Delta(H)\le D$.

\medskip
Our aim is to keep the exterior connected.
Sample vertices of $H$ independently with probability
$2\log D/k$ and add all undominated vertices. By expectation a
dominating set of size $O(n\log D/k)$ exists. Joining its members
at distance at most three gives a connected auxiliary graph.
Indeed, map each vertex of $H$ to itself if selected and otherwise to
a dominating neighbour. Adjacent vertices map to equal or adjacent
vertices of the auxiliary graph.
Adding shortest paths for a spanning tree of this graph gives
a connected dominating set $P$ of the same order. Thus $H-S$
is connected for every $S\subseteq A\setminus P$ and
$e(H-P)\ge kn/2-D|P|\ge kn/3$.

For each component $Q$ of $G-(A\cup Y)$ consider the union
of $Q$ and the labels meeting it. Call its external neighbours
the contacts of $Q$. They all lie in $A$, since each label
meets at most one vertex outside $A$. By $3$-connectivity and
$n>3$ there are at least three contacts. Forbid one triple of
them. Also forbid $N(y)$ for each
$y\in Y$ with $N(y)\subseteq A$. There are $O(Dn)$ forbidden
triples, since the components together send at most $Dn+|Y|$
edges to $A\cup Y$.

Sample $A\setminus P$ independently at rate $p=D^{-3/5}$ and
remove one predetermined vertex from each wholly sampled triple.
Before removal the expected edge count is at least $p^2kn/3$
and the expected order at most $pn$. A triple meeting $P$ costs nothing. For a triple
disjoint from $P$, conditional on its inclusion the designated
vertex has expected sampled degree at most $2+pD$, by simplicity
of $H$. Thus the expected edge loss is
\[
 O(Dnp^3(2+pD))=O\bigl((D^{-1/2}+D^{-1/10})p^2kn\bigr)=o(p^2kn).
\]
Since $pk\to\infty$, some remaining sample has more than twice
as many edges as vertices. Peel vertices of degree at most two.
In the remaining nonempty graph, join the first vertex of a longest
path to its farthest neighbour along the path. The cycle is even by
bipartiteness and has a chord by the minimum degree.

\medskip
Let $S$ be the vertices $x_1,\dots,x_r$ of this cycle in order,
and $y_i$ the label of $x_ix_{i+1}$ with indices modulo $r$.
Delete $S$ and the cycle labels from $G$. The connected graph
$H-S$ lifts via its labels to connect $A\setminus S$. Each $Q$
retains a contact outside $S$, directly or through a label that
survives because one of its ends does. Every surviving label meets
such a $Q$ or has a neighbour outside $S$ in $A$ by the forbidden
triples. The remainder is thus connected and even. Colour it
by criticality.

On the pairs $x_i,y_i$ form the simple graph $J$ joining pairs
linked by an edge of $G$. It contains the spanning cycle and is
not complete. Indeed each $y_i$ sees only its two cycle ends
in $S$ by the forbidden triples. The chord ends in $H$ share a
cubic neighbour, so are nonadjacent in $G$ by~\eqref{union}.
Thus the chord is missing from $J$.

Each pair sends $D+1$ edges outside itself, at least $d_J(i)$
to other pairs, leaving at least $d_J(i)$ colours absent on
its neighbours in the remainder. If adjacent lists differ,
colour one endpoint with a colour absent from the other's list.
The remaining graph is connected by the spanning cycle.
Greedily colour it in decreasing order of distance in that graph
from the other endpoint. Each vertex except the last has a later
neighbour, and one neighbour of the last uses a colour outside
its list. If all lists coincide, they have size at least
$\Delta(J)$, so Brooks' theorem~\cite{Brooks} applies as $J$
is neither complete nor an odd cycle. This extension adds only
isolated monochromatic edges, a contradiction.

\subsection{Vertices of degree at least four}
We now return to an arbitrary set $A$ of at least two high vertices.
Put $\lambda=L/4$ and
$h=\lceil D^{1/3}\rceil$. We consider only vertices $y$ of degree
between four and $t$ with at most one neighbour outside $A$.

We will represent the edges of a tree on $A$ by distinct small
vertices. Giving each the colour of either end lets us adjust
parities on $A$.

\medskip
Let $Y$ be any subset of the eligible vertices for $A$ of degree
at least four. It is
independent by Lemma~\ref{pair}, and $3\le |B_y|\le t$.
For each component $Q$ of $G-(A\cup Y)$ let $A_Q=N(Q)\cap A$
be its contacts and $Y_Q=N(Q)\cap Y$. The $Y_Q$ are disjoint,
as each $y$ has at most one neighbour outside $A$. Require that
every odd $Q$ with $Y_Q\ne\varnothing$ have $|Y_Q|=1$ and
$|A_Q|\le h$. To make $(A,Y)$ admissible in this sense, remove
one $y\in Y_Q$ from $Y$ per offending component. This replaces
just that component by the even component $Q+y$.

If the bound for these vertices fails, some pair has $|A|\ge2$ and
$|Y|\ge4\lambda(|A|-1)$. Enforcing admissibility loses at most
$|Y|/2+D|A|/h$ vertices, counting components with $|Y_Q|\ge2$
and those with $|A_Q|>h$. Since
$D|A|/h=o(\lambda(|A|-1))$ uniformly for $|A|\ge2$, we may choose an admissible pair
with $|A|\ge2$ and $|Y|\ge(\lambda+2)(|A|-1)$ minimising $|A|$.

We claim that at least $\lambda(s-1)$ traces cross any partition
$A_1,\ldots,A_s$ of $A$, with multiplicities. Put
$Y_i=\{y\in Y:B_y\subseteq A_i\}$. Refine along the components of
$G[A_i\cup Y_i]$. Each component contains a vertex of $A_i$,
and each internal trace stays in a single component because it is
joined by its label. The crossing count is unchanged, so it suffices
to prove the stronger bound for this refinement. We may thus assume
each $G[A_i\cup Y_i]$ connected and $s\ge2$.

For $(A_i,Y_i)$, a component that violates admissibility must meet
some $A_j$ with $j\ne i$. Indeed, every $y\in Y\setminus Y_i$ has
a neighbour in $A\setminus A_i$. A component avoiding those other
parts therefore avoids $Y\setminus Y_i$ too, so it is an old
component with no new contacts.

Contract all $A_j\cup Y_j$ to vertices $a_j$ and choose an
inclusion-minimal tree $T$ joining them in the resulting graph.
After deleting $a_i$, distinct components in the preceding count
remain distinct, as the other contracted sets are connected. Each
component meeting another part contains a neighbour of $a_i$ in
$T$, by following the tree path to that part. Thus at most
$\sum_i d_T(a_i)\le2(s-1)$ removals suffice to restore admissibility
for all the pairs, since every other tree vertex has degree at least
two. By minimality,
\[
 \sum_i|Y_i|\le(\lambda+2)(|A|-s)+2(s-1),
\]
including singleton parts where $Y_i$ is empty. Subtracting
proves the claim. In particular $d_Y(x)\ge\lambda$ for all $x\in A$.

\medskip
We now construct the tree on $A$.
If an odd $Q$ has $Y_Q=\{y\}$, then $|A_Q|\ge2$ by
$3$-connectivity since $|A|\ge3$.
For such $y$ put $S_y=B_y\cup A_Q$ and allow pairs $uv$ in $B_y$
only if $A_Q\setminus\{u,v\}\ne\varnothing$. For other $y$ put
$S_y=B_y$ and allow all pairs. At most one pair per trace is
excluded, so on each $B_y$ take a tree of allowed pairs labelled
by $y$. Take their union as a multigraph on $A$.

Use capacity $1/\lambda$ on each of these edges. Every partition
into $j$ parts has crossing capacity at least $j-1$, since every
crossing trace supplies a crossing edge. For Lemma~\ref{connector}
take a group per label and a row per $x\in A$ counting edges with
$x\in S_y$. Each group has capacity at most $t/\lambda=o(1)$.
Each $x$ belongs to at most $D$ traces and meets at most $D$
distinct components, each of which contributes to at most one
enlargement. Thus $x$ belongs to at most $2D$ sets $S_y$,
so the rows have size
at most $2Dt$ and each edge occurs in at most $2h$ rows.
We obtain a spanning tree on $A$ with distinct labels, called
\emph{witnesses}. The ends of the edge labelled $y$ are its tree ends.
Make $S_y$ a clique for every witness in a graph $J$ on $A$. Since
the row bound gives $O(Dt/\lambda+\log D)$ selected sets per vertex,
\[
 \Delta(J)=O\bigl(h(Dt/\lambda+\log D)\bigr)=o(\lambda).
\]

\medskip
We next decide which components to colour immediately.
Colour every even $Q$ by criticality. Each odd $Q$ with
$|A_Q|>h$ has $Y_Q=\varnothing$ by admissibility and will be
coloured with its first coloured contact in $A$. Defer all other
odd $Q$, as follows.
\begin{itemize}
\item When $Y_Q=\varnothing$ defer $Q$ as an odd piece. It has
at least three contacts by $3$-connectivity.
\item When $Y_Q=\{y\}$ for a nonwitness defer $Q+y$ as an even piece.
\item When $Y_Q=\{y\}$ for a witness defer $Q$ as a special piece,
fixing a contact $p_Q\in A_Q$ different from both tree ends of $y$.
\end{itemize}
Call the first two types ordinary pieces. A vertex $y\in Y$ outside
the deferred even pieces is called \emph{free}. All witnesses are free. For free $y$, write $f_y$ for the colour
of its neighbour outside $A$, if any. If that neighbour lies in a special piece, we fix
$f_y$ when colouring it. Otherwise $f_y$ is fixed.

Start $F$ with $J\cup G[A]$. For each ordinary piece $Z$,
make a clique on the contacts sending at least $4h$ edges to $Z$.
Here the contacts of $Q+y$ are $A_Q\cup B_y$. Since there are
at most $h+t\le2h$ contacts, the added degree at $x$ is at most
$d_{Z\setminus Y}(x)$, including when $Z=Q+y$.
Writing $E_0$ for the union of even components and odd components
with more than $h$ contacts, we have
\[
 d_{E_0}(x)+d_F(x)\le D-d_Y(x)+\Delta(J)\le D-0.9\lambda .
\]
Indeed, edges from $x$ to $E_0$, $A$ and the various $Z\setminus Y$
are disjoint and avoid $Y$. Including $G[A]$ in $F$ ensures a proper
colouring of $A$.

\medskip
We colour $A$ in two stages, starting with selected contacts.
Let $J_0$ make a clique on each $B_y$ and on the contacts of
each ordinary odd piece with at most $100$ contacts.
Choose $P\subseteq A$ meeting $A_Q$ for every odd $Q$ with
$|A_Q|>h$, with $|N_{J_0}(x)\cap P|\le D^{3/4}$ for all $x$,
and containing at most $j/8$ of the contacts of any ordinary
odd piece with $j>100$ contacts.
Indeed select independently with probability $D^{-3/10}$,
testing hits on just $h$ fixed contacts per component.
The first two failure probabilities are exponentially small in a
positive power of $D$ by Chernoff's bound, since $\Delta(J_0)=O(Dt)$.
The third is at most $2^jD^{-3j/80}=o(D^{-3})$.
Each trial occurs in $O(Dt)$ tests of size $O(Dt)$, so the
symmetric local lemma applies.

Mark $P$ and colour it greedily. At the first coloured contact of each
odd $Q$ with $|A_Q|>h$, colour $Q$ with that contact by criticality,
permuting colours to agree there. No other agreement arises since
$Y_Q=\varnothing$ and no other contact is coloured.
At $x\in P$ avoid the colours of already coloured neighbours in
$E_0$ and of earlier neighbours in $F\cup J_0$. Also avoid defined
$f_y$ for witnesses with tree end $x$, and colours occurring as
$f_y$ for more than $D^{1/8}$ adjacent free nonwitnesses.
These extra exclusions cost $o(\lambda)+D^{7/8}$ by the witness
bound, so the choices exist.

For each free nonwitness with exactly one marked contact
$p\in B_y\cap P$ and $f_y$ equal to its colour, add a clique on
$B_y\setminus P$ to $F$. This adds at most
$tD^{3/4}D^{1/8}=o(\lambda)$ to each unmarked degree, by the
$J_0$ bound and the exclusion at $p$.

\medskip
The unmarked vertices will be coloured from lists.
At $x\in A\setminus P$ exclude colours on neighbours in $E_0$
and on marked neighbours in $F\cup J_0$, as well as defined
$f_y$ for witnesses with tree end $x$. The list size exceeds the degree of $x$ in $F[A\setminus P]$ by at least $m=\lfloor\lambda/2\rfloor$.
Choose a uniform proper list colouring of $F[A\setminus P]$.
At each vertex, any specified colour has probability at most $1/m$
given all the others, since at least $m$ choices remain and are equiprobable.
Averaging gives the same bound under any positive-probability
conditioning on those other colours.

Require a unique colour on the contacts of each ordinary odd piece,
and a unique colour different from $f_y$ (if defined) on $B_y$ for
each free nonwitness. Here unique means occurring exactly once.
Every forbidden $f_y$ in these random tests is already fixed.
For a witness meeting a special piece we instead impose the two
restrictions when that piece is coloured below.
On an ordinary odd piece with at most $100$ contacts, any marked
contact has unique colour by $J_0$. Indeed the marked contacts
were coloured greedily and all unmarked lists avoid their colours.
This also holds on $B_y$, and
if the sole marked contact there has colour $f_y$, the added clique
makes all remaining colours unique as well.

If there are at least two marked contacts on $B_y$, their colours
are distinct, so at least one avoids $f_y$.

For a remaining requirement with $j$ entries, $k$ of them unmarked,
we have $3\le j\le h$, $k\ge7j/8$, and $k=j$ if $j\le100$.
Expose the unmarked entries in order, counting $f_y$ when defined
and any marked colours as already seen. On failure each newly seen colour occurs at least twice,
so at least $k-\lfloor j/2\rfloor$ choices repeat a seen colour.
Even conditional on arbitrary colours outside the unmarked entries,
failure thus has probability at most
\[
 2^k((j+1)/m)^{k-\lfloor j/2\rfloor}=O(D^{-9/5}).
\]
Indeed the exponent is at least two for $j\le100$. For $j>100$
it is at least $3j/8$, and $(j+1)/m=O(D^{-17/30})$ since $j\le h$. Use the lopsided local lemma, joining events
sharing an unmarked entry. The dependency degree is $O(hD)$
since each vertex occurs in at most $2D$ requirements. Since $h=O(D^{1/3})$, the product of
the failure bound and the dependency degree tends to zero. The
avoidance of any family of
nonneighbours is determined by colours outside the tested entries,
so the conditional bound is preserved by averaging.

\medskip
By criticality, colour each ordinary odd piece with a uniquely coloured
contact, each special piece with $p_Q$, and each even piece alone.
Permute colours to preserve the chosen contact's colour, if any,
and avoid all other monochromatic edges to $A$. For special pieces,
$f_y$ must also avoid both tree end colours. By uniqueness or the
clique on $S_y$, no restriction targets the prescribed colour.

For any such target colour, at most one contact of that colour sends
at least $4h$ edges to the piece by $F$ (in a special piece all contacts form a clique in $J$). This contact sends at
most $D-\lambda+1$ edges since at most one of its $Y$-neighbours
belongs to the piece. The others send at most $8h^2$ edges in total.
The restriction on $f_y$ and the prescribed contact exclude at most
two further preimages per target. Thus at least
\[
 K-(D-\lambda+1)-8h^2-2\ge\lambda/2>2h+2
\]
preimages remain. The only targets are contact colours and, for special
pieces, the two tree end colours. Choose distinct preimages greedily
for these at most $2h+2$ targets and extend to a permutation.

Give each free nonwitness its required unique colour and each witness
either tree end's colour. Both are unique on its trace by $J$ and
avoid $f_y$ when defined. Thus each free vertex is a monochromatic
leaf, and all vertices outside $A$ have odd monochromatic degree.
Since $|G|$ is even, an even number of vertices in $A$ need a parity
change. Switch the witnesses on the tree edges given by Section~1,
toggling precisely the two ends of each edge.

The colouring of $A$ remains proper. Each exterior piece or component
meets the monochromatic stars through at most one contact, with which
it was coloured. Gluing these forests creates no cycle, contradicting
criticality and proving Theorem~\ref{two}.
\hfill$\square$

\section{Prescribed parities and concluding remarks}\label{sec:parities}
The bound for odd forests also gives the corresponding result
for any feasible assignment of degree parities.

\begin{corollary}\label{prescribed}
For sufficiently large $D$, set $K=D+1$. Let $G$ have maximum degree at most $D$ and
let $\lambda:V(G)\to\F$ sum to zero on each component. There is
a colouring into induced forests with at most $K$ colours in which each vertex $v$ has
monochromatic degree congruent to $\lambda(v)$ modulo two.
\end{corollary}
\begin{proof}
Fix $D$ and minimise the order of a counterexample over all graphs
and prescriptions. It is connected, since components can reuse the
same colours. If $z$ is a cutvertex,
colour each component $Q$ of $G-z$ together with $z$, giving $z$
the local prescription $\sum_{v\in Q}\lambda(v)$. By minimality
this is possible. Align the colours at $z$ by permutations. A union of forests meeting at only $z$
is still a forest. The local prescriptions sum to $\lambda(z)$, a contradiction. Thus deleting
any vertex leaves a connected graph or the empty graph. If a vertex
has prescription zero, delete it and colour the rest by minimality,
then give it a colour missing from its neighbours since $K>D$.
This adds an isolated vertex to one colour class, as allowed for
prescription zero. Hence
all prescriptions are one, and Theorem~\ref{critical} applies.
\end{proof}

\bigskip
The proof of Theorem~\ref{critical} requires $D$ to be sufficiently
large for two reasons.
First, the number of incidences charged to each owner must be
negligible compared with $D$. Second, the list colourings in
Sections~\ref{sec:colour} and~\ref{sec:main} must work even when
only a very small fraction of the palette is available.
Neither step uses a bound on the order of $G$. The argument does
not determine the least possible threshold $D_0$. The remaining question is
whether Conjecture~\ref{conj:odd} holds without a lower bound on
$\Delta(G)$. For each fixed degree bound,
the proof of Corollary~\ref{prescribed} shows that the all-odd case
already implies the corresponding prescribed-parity statement.

\section*{Use of generative AI}
The author used ChatGPT (OpenAI) to discuss proof strategies, check proofs,
and improve the exposition. The author takes full responsibility for the
results presented in this manuscript.

\end{document}